\documentclass[a4paper, 11pt,reqno]{amsart}

\usepackage{amsmath,amsthm,amsbsy,amssymb}
\usepackage{arydshln} 
\usepackage{array}
\usepackage{booktabs} 
\usepackage{lipsum}
\usepackage{comment}

\makeatletter
\newcommand{\leqnos}{\tagsleft@true\let\veqno\@@leqno}
\newcommand{\reqnos}{\tagsleft@false\let\veqno\@@eqno}
\reqnos
\makeatother

\usepackage{xcolor} 
\definecolor{orange}{rgb}{1,0.5,0}
\definecolor{Red}{rgb}{.795,0.015,0.017}
\definecolor{Ggreen}{rgb}{0.,0.675,0.0128}
\definecolor{Bblue}{rgb}{0.16,.32,0.91}
 \usepackage[backref=page]{hyperref}
\hypersetup{
    colorlinks = true,
linkcolor={red},
urlcolor={blue},
citecolor={Ggreen},    
urlcolor = {blue},
citebordercolor = {0.33 .58 0.33},
 linkbordercolor = {0.99 .28 0.23},
 pdftitle={A Stern-Brocot index for q-deformed rationals},
 pdfauthor={BCZ}
}

\usepackage{mathrsfs}

\newcommand{\cO}{\mathcal O}

\usepackage{bm}
\newcommand*{\B}[1]{\ifmmode\bm{#1}\else\textbf{#1}\fi}

\newcommand{\NN}{\mathbb{N}}

\newcommand{\QQ}{\mathbb{Q}}
\newcommand{\RR}{\mathbb{R}}
\newcommand{\ZZ}{\mathbb{Z}}

\usepackage{mathtools}

\usepackage{stmaryrd}
\newcommand{\bbraket}[1]{{\llbracket #1 \rrbracket}}

\newcommand{\colgr}{\color[rgb]{0.0, 0.56, 0.1}} 

\newcommand{\grfrc}[1]{{\colgr \mathbf{#1}}}

\newcommand{\nolf}[2]{\genfrac{}{}{0pt}{1}{#1}{\color{blue}{\llbracket #2 \rrbracket}}}

\newcommand{\sdfrac}[2]{\mbox{\small$\displaystyle\frac{#1}{#2}$}}

\usepackage{xspace}

\usepackage{enumitem} 
\makeatletter
\def\namedlabel#1#2{\begingroup
    #2%
    \def\@currentlabel{#2}%
    \phantomsection\label{#1}\endgroup
}
\makeatother

\usepackage{float}

\DeclareMathOperator{\ov}{v}

\newcommand{\q}[1]{\mathopen{[}#1\mathclose{]}_q}

\newcommand{\oq}[1]{\mathopen{\Bigl[}#1\mathclose{\Bigr]}_q}
\newcommand{\ovq}[2]{\ov_{#1}\mathopen{}\bigl(\q{#2}\bigr)}  

\renewcommand{\pmod}[1]{\left( \mathrm{ mod\;}#1\right)}

\numberwithin{equation}{section}

\theoremstyle{plain}
\newtheorem{theorem}{Theorem}[section]
\newtheorem{corollary}{Corollary}[section]

\newtheorem{lemma}{Lemma}[section]
\newtheorem{proposition}{Proposition}[section]

\theoremstyle{remark}
\newtheorem{remark}{Remark}[section]
\newtheorem*{remark*}{Remark}
\newtheorem*{example*}{Example}
\newtheorem*{examples*}{Examples}

\newtheorem*{theorem*}{Theorem}

\theoremstyle{definition}
\newtheorem{definition}{Definition}[section]

\usepackage{subfigure}  
\usepackage{float}
\usepackage[pdftex]{graphicx}
\graphicspath{{IMAGES-DENOMINATORS}{IMAGES-ORBITS/}{IMAGES/}{./}}
\usepackage[]{caption}
\renewcommand*{\backref}[1]{}
\renewcommand*{\backrefalt}[4]{%
  \ifcase #1 %
No citations.
  \or
(page #2).%
  \else
(pages #2).%
  \fi%
}
\usepackage{cite}

\usepackage{tikz,}
\usetikzlibrary{trees,positioning}
\usetikzlibrary{math} 
\usetikzlibrary {shapes.multipart}

\usepackage{nicematrix}
\makeatletter
\renewcommand*\env@matrix[1][\arraystretch]{%
  \edef\arraystretch{#1}%
  \hskip -\arraycolsep
  \let\@ifnextchar\new@ifnextchar
  \array{*\c@MaxMatrixCols c}}
\makeatother

\usepackage{stmaryrd}

\usepackage[]{mdframed}

\usepackage{tikz-cd} 
\date{December 29, 2026}
\begin{document}
\title[A Stern-Brocot index for $q$-deformed rationals]
{A Stern-Brocot index for $q$-deformed rationals}

\author[Florin P. Boca]{Florin P. Boca}
\address[Florin P. Boca]{Department of Mathematics, University of Illinois at Urbana-Champaign, Urbana, IL 61801, USA.}
\email{fboca@illinois.edu}

\author[Cristian Cobeli]{Cristian Cobeli}
\address[Cristian Cobeli]{``Simion Stoilow'' Institute of Mathematics of the Romanian Academy,~21 Calea Griviței Street, P. O. Box 1-764, Bucharest 014700, Romania}
\email{cristian.cobeli@imar.ro}

\author{Alexandru Zaharescu}
\address[Alexandru Zaharescu]{Department of Mathematics, University of Illinois at Urbana-Champaign, Urbana, IL 61801, USA,
%
and 
``Simion Stoilow'' Institute of Mathematics of the Romanian Academy,~21 
Calea Griviței 
Street, P. O. Box 1-764, Bucharest 014700, Romania}
\email{zaharesc@illinois.edu}

\makeatletter
\@namedef{subjclassname@2020}{\textup{2020} Mathematics Subject Classification}
\makeatother


\dedicatory{Dedicated to the memory of Florian Luca}

\begin{abstract}
We define a polynomial-valued index for the vertices of a Stern--Brocot array 
in the setting of the Morier-Genoud and Ovsienko $q$-deformation of rationals. Negative continued fractions
are used to provide explicit formulas for these indices.
Their moments are expressed in terms of Stirling numbers.
\end{abstract}
\maketitle

\section{\texorpdfstring{Introduction}{Introduction}}

Suppose that $r'/s' < r/s < r''/s''$ are non-negative rational numbers such  that
\begin{equation*}
rs' -r' s =1= r''s-rs''.    
\end{equation*}
Then
\begin{equation}
s'+s''=\ov s\quad \text{and} \quad r'+r''=\ov r,
\quad{where} \  \ov:=r''s'-r's'' \in \NN ,
\end{equation}
or, in $\operatorname{SL}(2,\ZZ)$-notation,
\begin{equation*}
    \left( \begin{matrix} r & r' \\ s & s' \end{matrix}\right) \left( \begin{matrix}
        \ov & 1 \\ -1 & 0 \end{matrix} \right) =
        \left( \begin{matrix} r'' & r \\ s'' & s
        \end{matrix} \right) .
\end{equation*}
Such rational triples naturally arise, for instance, as consecutive
Farey fractions \cite{HS2004,BZG2002,BCS2024} or as consecutive
$\operatorname{SL}(2,\NN)$-saturated Farey fractions
\cite{ABCZ2026a,ABCZ2027} of order $Q$.   They also arise in the
Stern-Brocot construction employed in this paper, which arranges the rational numbers 
in $[0,1]$ through mediants applied to any consecutive elements, and at any level.

The classical Stern enumeration and its extensions are discussed, among many other places, 
in~\cite{Bac2010,CW2000,Rez2008,Lin1969,Nor2010,Urb2001}, while connections 
with the distribution of rational numbers, dynamics, AF algebras, and continued fractions occur, for instance, in \cite{BI2009,Boca2017,KS2007,KS2012b,He2016,KMS2016,FK2010,BDS2019,MZ2004,BL2018,Eck2011,Mun2009,DIK2007}. 
Various other algebraic and geometric viewpoints include, for instance,~\cite{Boca2008a,Boca2008b,ABCZ2026a, ABCZ2027,M-GOT2015,HMST2016,Nat2015}.

Keeping the earlier fractions at each step gives a useful 
representation for the Stern-Brocot construction, called \textit{Pascal triangle with memory}, in which each level 
contains both the new mediants and all preceding levels. 
Besides its continued-fraction description, this construction carries 
an integer-valued local \textit{index}, defined by  
\begin{align}\label{equation_DefinitionValence}
 \ov_Q(r/s) :=\frac{s'+s''}{s}=\frac{r'+r''}{r}=r''s'-r's'' \in \NN,
\end{align}
where $r'/s' < r/s < r''/s''$ are consecutive fractions at a fixed level $Q$. 
Taking into account the close connection between the denominators of the labels 
in the Stern-Brocot array and the diatomic Stern sequence $(S_n)_{n\ge 0}$, define the index of the latter as the positive integer sequence $(\nu_n)_{n\ge 1}$ given by
\begin{equation}\label{SternSequenceDef}
\nu_n :=\frac{S_{n-1}+S_{n+1}}{S_n},
\end{equation}
and considered in Stern's seminal paper~\cite[Eq. (4)]{Ste1858} 
(see also~\cite{Bac2010}).
The well-known correspondence between rational and dyadic numbers given 
by the Minkowski question mark function $?:[0,1]\rightarrow [0,1]$ 
shows that the local index at level $Q$ of a rational $f$ 
with $?(f)=2^a b/2^Q$, $a,b\ge 0$, and odd $b$ is given by 
\begin{equation}\label{indexformula}
\ov_Q (f) =1+2a.
\end{equation}
Although the index values have a discrete distribution at each finite level, 
the corresponding normalized index-weighted measures converge, 
as the level tends to infinity, to the Minkowski measure.
A plain application of \eqref{indexformula} in
Proposition \ref{indexdistribution} shows that the local index $\ov_Q$ 
is equidistributed with respect to the measure $d?$ as $Q\rightarrow \infty$. 

In the context of the Stern-Brocot array, the local index $\ov_Q(r/s)$ 
is equal to $1+2\lfloor s'/s\rfloor$, where $s'$ denotes 
the denominator of the predecessor of $r/s$ at level $Q$. It has 
a continuous representation discussed 
in Remark~\ref{Remark_IndexBcZ}, given by the area preserving injective map
\begin{equation}\label{Smap}
S:(0,\infty)^2 \rightarrow (0,\infty)^2,\quad
S(x,y)=\bigg(y,\bigg( 1+2\bigg\lfloor \frac{x}{y}
\bigg\rfloor \bigg) y-x \bigg) .
\end{equation}
This is the analogue of the map  
$r/s \mapsto \lfloor (s'+Q)/s \rfloor$,
with $s'$ representing the multiplicative
inverse of $r\pmod{s}$ in the interval $(Q-s,Q]$,
which characterizes the essence of the construction of 
the Farey sequence~\cite{ABCZ2001,BZG2002}.

Next, we introduce in Definition~\ref{Def10} a natural deformation of this index
in the setting of Morier-Genoud and Ovsienko~\cite{M-GO2020}, where 
$q$-deformed rationals $[f]_q$ are obtained by replacing each rational $f$ by its canonical 
$q$-deformed numerator--denominator pair while retaining 
the determinant defining the index. The resulting object is a polynomial $\ov_Q([f]_q)$ 
in $q$ with non-negative integer coefficients, which
depends on the level, as well as on the $q$-deformation $[f]_q$ of the rational $f$.
An explicit formula for $\ov_Q([f]_q)$ through negative continued fractions is provided 
in Corollary~\ref{CorollaryValenceExpression}.
Relevant background for $q$-deformed rationals includes the
Farey-boat survey~\cite{M-GO2019}, the modular-group deformations 
from~\cite{LM-G2021} and, in a 
different direction, the polynomial Stern sequence considered in~\cite{DS2007}.
However, we prefer to focus here on $q$-deformations of rationals in $(0,1)$ instead of $(1,\infty)$.

To understand how the values of the Farey indices vary at a certain level, 
different averages have been studied.
Such examples are the closed-form formulas proved for Farey indices in~\cite{HS2004} 
and for $\operatorname{SL}(2,\NN)$-saturated Farey indices in~\cite{ABCZ2027}. 
Both state that the sums of the corresponding indices 
at level $Q$ are $3$ times the number of fractions at level $Q$ minus~$1$. 
The same property trivially holds for the sum of all level $Q$ 
Stern-Brocot indices $\ov_Q (f)$ considered here. 
This immediately shows that the average value of 
the positive integer sequence $(\nu_n)_{n\ge 1}$ is equal to $3$.

In the second part of the paper, we introduce and study 
the moments $\q{T(Q,r)}$ of the $q$-deformed Stern-Brocot indices, 
obtained by summing the $r$-th powers of indices associated to 
the $q$-deformed fractions at level $Q$ in the Stern-Brocot array.
Our principal algebraic result is the formula
\begin{equation}\label{equation_mainmoment}
   \q{T(Q,r)} = 1+[2Q+2]_q^r+
 \sum_{k=1}^{Q-1}2^{k-1}q^{kr}\bigl(1+[2(Q-k)+1]_q^r\bigr),
\end{equation}
where $[n]_q=1+q+\cdots+q^{n-1}$ for $n\ge 1$. 
The right-hand side of~\eqref{equation_mainmoment} records the pairing 
of every new fraction, apart from the last one, with its old successor. 
It provides explicit coefficient formulas and allows the coefficient geometry 
to be separated from the continued-fraction calculations.

\begin{figure}[thb]
\centering
\hfill
\includegraphics[width=0.48\textwidth]{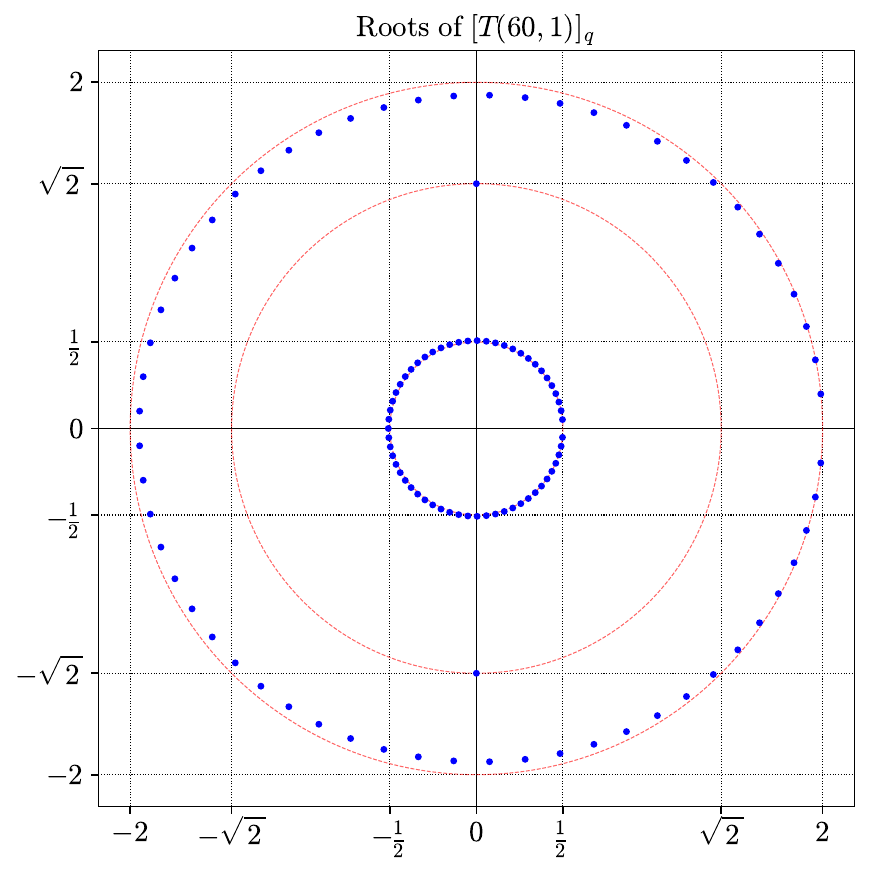}
\ \
\includegraphics[width=0.48\textwidth]{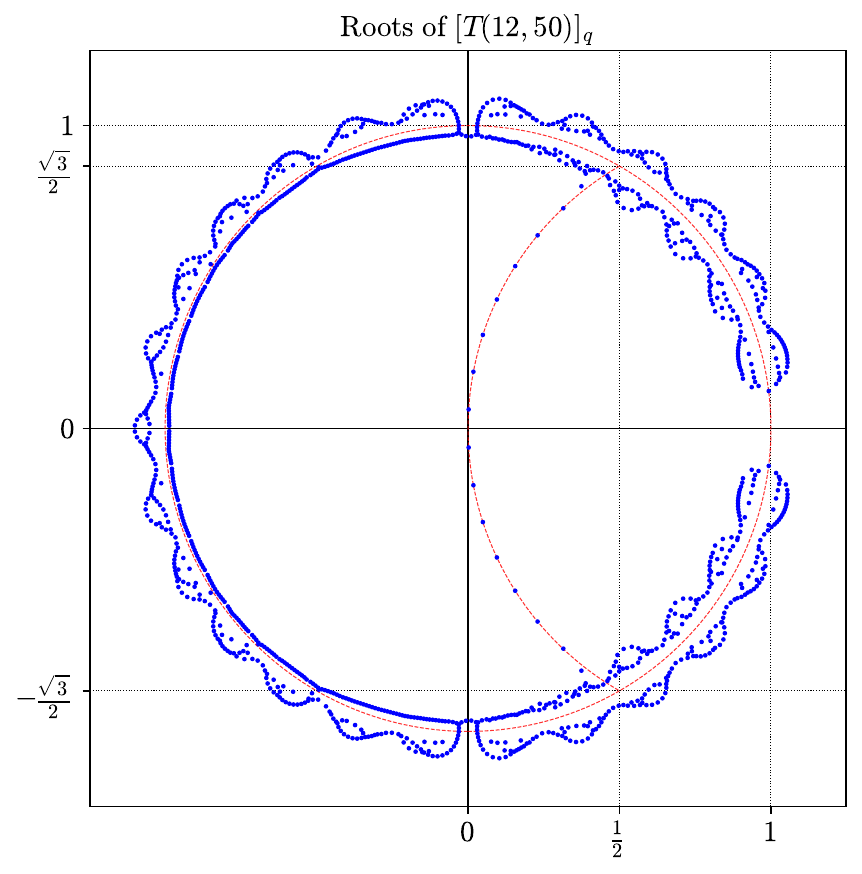}
\hfill\mbox{}
\caption{The roots of the polynomials $\q{T(60,1)}$ and $\q{T(12,50)}$.
}
\label{FigureRootsOfTQ}
\end{figure}

Polynomials $\q{T(Q,r)}$, which are also referred to as $T_{Q,r}(q)$ to
emphasize their variable~$q$, have a few noticeable properties.
For instance, we observed that the roots of $\q{T(Q,r)}$ converge numerically 
towards certain arcs of a circle, and in the limit, they tend to be equidistributed.
Two such examples are shown in Figure~\ref{FigureRootsOfTQ}.
There, the degrees of the polynomials are $121$ and $1250$, respectively.
Note the two isolated roots of $\q{T(60,1)}$, 
which are very close to $\pm i\sqrt{2}$, 
and the sixteen isolated roots of $\q{T(12,50)}$, which are near the arc of the circle $C((1,0),1)$ that lies inside~$C((0,0),1)$.
As an exemplification of the information encompassed by $\q{T(Q,r)}$, 
Theorem~\ref{Theorem_LimitMoment} realizes 
sequence~\cite[{\href{https://oeis.org/A080253}{A080253}}]{OEIS}.
Thus, the normalized limiting moment sequence
$(2^{-Q}T_{Q,r}(1))_r$, attained as $Q$ tends to infinity,
turns out to coincide with Fishburn's signed orders 
counts~\cite[Lemma 2.3]{Fis2001}.
In this paper, nonetheless, we mainly focus on establishing the general framework 
in which polynomials~$\q{T(Q,r)}$ arise.

\begin{figure}[thb]
\centering
\hfill
\includegraphics[width=0.323\textwidth]
{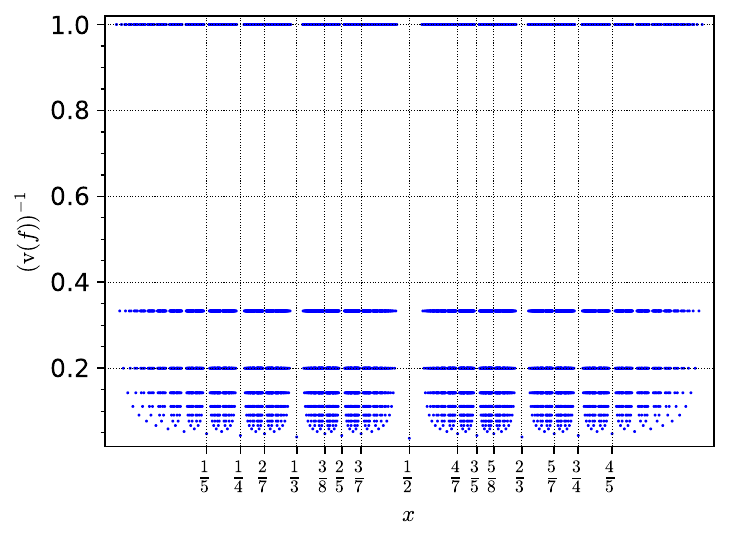}
\includegraphics[width=0.323\textwidth]
{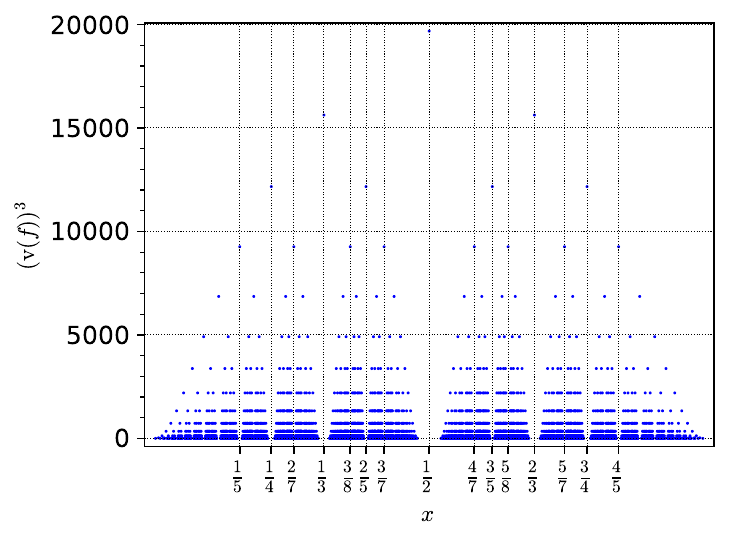}
\includegraphics[width=0.323\textwidth]{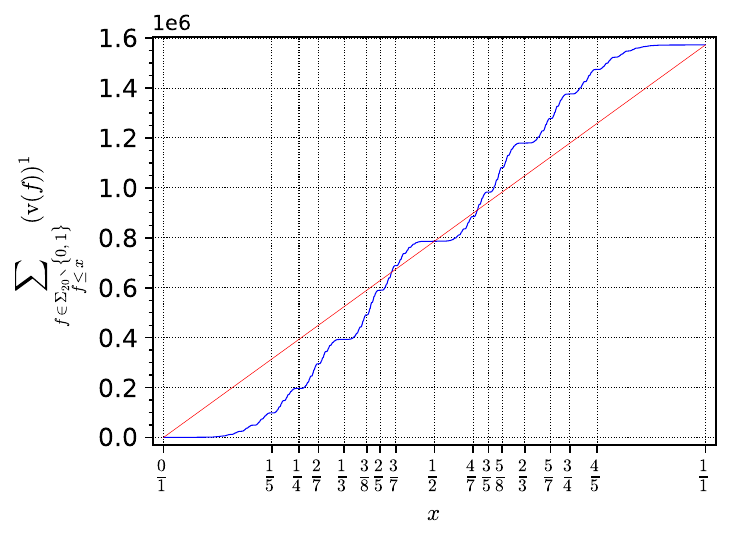}
\hfill\mbox{}
\caption{The powers $(\ov_{15}(f))^{r}$ for $f\in\Sigma_{15}\setminus\{0,1\}$
for $r=-1$ (left), $r=3$~(center),
and the partial sums %
\protect$\sum\limits_{f\in\Sigma_{20}^*\cap [0,x]} \ov_{20}(f)$ (right).
}
\label{FigurePowerOfValences}
\end{figure}

The outline of the paper is as follows. Section~\ref{Section_Algebra} 
develops the local algebra, in both non-deformed and 
$q$-deformed situations, and defines the index as a polynomial in $q$.
In Section~\ref{SectionSumre1}, we treat the first moment.
The combinatorial relevance of $\q{T(Q,r)}$ is the subject of 
Section~\ref{Section_Gauss-Stirling}, where we obtain formulas 
in which $\q{T(Q,r)}$ is expressed as weighted sums of Stirling numbers.
Figures~\ref{FigureRootsOfTQ}~and~\ref{FigurePowerOfValences} were drawn using 
\href{https://www.sagemath.org}{\texttt{SageMath} 10.7}, whilst the others were generated directly in the \LaTeX\ file using the \texttt{tikz} library.

\section{Algebra}\label{Section_Algebra}
\subsection{Continued fractions and levels}

Every rational number in the interval $(0,1)$ can be expressed as a regular continued fraction 
\begin{equation*}
    [a_1,\dots,a_m]  :=
    \dfrac{1}{a_1+\dfrac{1}{a_2+\dfrac{1}{\ddots +\dfrac{1}{a_m}}}}
    , \quad a_i \ge 1, 
\end{equation*}
or as a negative continued fraction
\begin{equation*}
    [[c_1,\dots,c_\ell ]]  := 
    \dfrac{1}{c_1-\dfrac{1}{c_2-\dfrac{1}{ \ddots -\dfrac{1}{c_\ell}}}}, 
    \quad c_i \ge 2.
\end{equation*}

The expansion of the negative continued fraction is unique, while the regular continued fraction 
is unique except for an ambiguity in the last digit due to the equality
\begin{align*}
   [a_1,\dots,a_{m-1},a_m,1]=[a_1,\dots, a_{m-1},a_m+1]. 
\end{align*}
For this reason, any rational in $(0,1)$ can be written with an even number of digits 
$[a_1,\dots,a_{2m}]$.

We have (see~\cite[Eq.~(19), page 37]{Hir1973} and~\cite[Eq.~(2.6)]{M-GO2020})
\begin{equation}\label{eq1}
   [a_1,\dots,a_{2m}]=[[c_1,\dots,c_\ell]],
\end{equation}
with
\begin{equation}\label{eq2}
   (c_1,\dots,c_\ell)=(a_1+1,\underbrace{2,\dots,2}_{a_2 -1},
    a_3+2, \underbrace{2,\dots ,2}_{a_4-1} ,\dots,
    a_{2m-1}+2,\underbrace{2,\dots,2}_{a_{2m}-1} ).
\end{equation}
For instance,
\begin{equation*}
    [2,1,3,3,2]=[2,1,3,3,1,1] =[[3,5,2,2,3]].
\end{equation*}

To shorten notation, we denote
\begin{equation}\label{equation_2_m}
   2_m :=\underbrace{2,\dots,2}_{m\ge 0}.
\end{equation}

We define 
\begin{equation}\label{eq2_1}
   c([[c_1,\dots,c_\ell]]):=c_1+\cdots +c_\ell-\ell \quad \text{and}\quad
   h([a_1,\dots,a_{2m}]):=a_1+\cdots +a_{2m}.
\end{equation}
As a corollary of~\eqref{eq1} and~\eqref{eq2}, we infer
\begin{equation}\label{eq3}
   c(f)=h(f)-1,\ \  \text{ for all  $f\in \QQ \cap (0,1)$.}
\end{equation}

\hfill
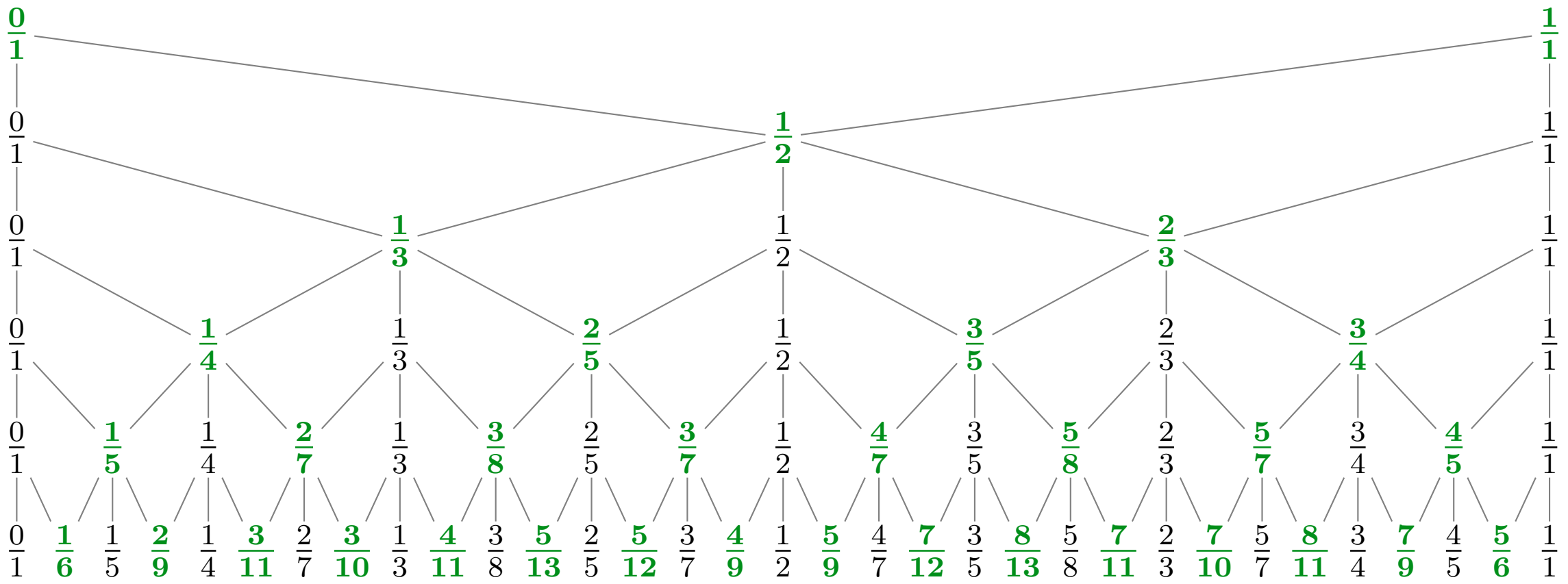
\begin{figure}
\tikzmath{\y1 =0; \y2=-1; \y3 =-2; \y4=-3; \y5 =-4; \y6=-5;
\w = 7.4;
}
\begin{tikzpicture}[every node/.style={font=\large, inner sep=1pt}, level distance=1.05mm, sibling distance=1mm]

\node[fill=green!0] (A00-1) at (-\w,\y1) {$\grfrc{\frac 01}$};
\node[fill=green!0] (A32-1) at (\w,\y1) {$\grfrc{\frac  11}$};

\node[fill=yellow!0] (A00-2) at (-\w,\y2) {$\frac 01$};
\node[fill=green!0] (A16-2) at (0,\y2) {$\grfrc{\frac 12}$};
\node[fill=yellow!0] (A32-2) at (\w,\y2) {$\frac  11$};

\node[fill=yellow!0] (A00-3) at (-\w,\y3) {$\frac 01$};
\node[fill=green!0] (A08-3) at (-\w/2,\y3) {$\grfrc{\frac 13}$};
\node[fill=yellow!0] (A16-3) at (0,\y3) {$\frac 12$};
\node[fill=green!0] (A24-3) at (\w/2,\y3) {$\grfrc{\frac 23}$};
\node[fill=yellow!0] (A32-3) at (\w,\y3) {$\frac  11$};

\node[fill=yellow!0] (A00-4) at (-\w,\y4) {$\frac 01$};
\node[fill=green!0] (A04-4) at (-\w*3/4,\y4) {$\grfrc{\frac 14}$};
\node[fill=yellow!0] (A08-4) at (-\w/2,\y4) {$\frac 13$};
\node[fill=green!0] (A12-4) at (-\w/4,\y4) {$\grfrc{\frac 25}$};
\node[fill=yellow!0] (A16-4) at (0,\y4) {$\frac 12$};
\node[fill=green!0] (A20-4) at (\w/4,\y4) {$\grfrc{\frac 35}$};
\node[fill=yellow!0] (A24-4) at (\w/2,\y4) {$\frac 23$};
\node[fill=green!0] (A28-4) at (\w*3/4,\y4) {$\grfrc{\frac 34}$};
\node[fill=yellow!0] (A32-4) at (\w,\y4) {$\frac  11$};

\node[fill=yellow!0] (A00-5) at (-\w*8/8,\y5) {$\frac 01$};
\node[fill=green!0] (A02-5) at (-\w*7/8,\y5) {$\grfrc{\frac 15}$};
\node[fill=yellow!0] (A04-5) at (-\w*6/8,\y5) {$\frac 14$};
\node[fill=green!0] (A06-5) at (-\w*5/8,\y5) {$\grfrc{\frac 27}$};
\node[fill=yellow!0] (A08-5) at (-\w*4/8,\y5) {$\frac 13$};
\node[fill=green!0] (A10-5) at (-\w*3/8,\y5) {$\grfrc{\frac 38}$};
\node[fill=yellow!0] (A12-5) at (-\w*2/8,\y5) {$\frac 25$};
\node[fill=green!0] (A14-5) at (-\w*1/8,\y5) {$\grfrc{\frac 37}$};
\node[fill=yellow!0] (A16-5) at (0,\y5) {$\frac 12$};
\node[fill=green!0] (A18-5) at (\w*1/8,\y5) {$\grfrc{\frac 47}$};
\node[fill=yellow!0] (A20-5) at (\w*2/8,\y5) {$\frac 35$};
\node[fill=green!0] (A22-5) at (\w*3/8,\y5) {$\grfrc{\frac 58}$};
\node[fill=yellow!0] (A24-5) at (\w*4/8,\y5) {$\frac 23$};
\node[fill=green!0] (A26-5) at (\w*5/8,\y5) {$\grfrc{\frac 57}$};
\node[fill=yellow!0] (A28-5) at (\w*6/8,\y5) {$\frac 34$};
\node[fill=green!0] (A30-5) at (\w*7/8,\y5) {$\grfrc{\frac 45}$};
\node[fill=yellow!0] (A32-5) at (\w*8/8,\y5) {$\frac 11$};

\node[fill=yellow!0] (A00-6) at (-\w*16/16,\y6) {$\frac 01$};
\node[fill=green!0] (A01-6) at (-\w*15/16,\y6) {$\grfrc{\frac 16}$};
\node[fill=yellow!0] (A02-6) at (-\w*14/16,\y6) {$\frac 15$};
\node[fill=green!0] (A03-6) at (-\w*13/16,\y6) {$\grfrc{\frac 29}$};
\node[fill=yellow!0] (A04-6) at (-\w*12/16,\y6) {$\frac 14$};
\node [fill=green!0](A05-6) at (-\w*11/16,\y6) {$\grfrc{\frac 3{11}}$};
\node[fill=yellow!0] (A06-6) at (-\w*10/16,\y6) {$\frac 27$};
\node[fill=green!0] (A07-6) at (-\w*9/16,\y6) {$\grfrc{\frac 3{10}}$};
\node[fill=yellow!0] (A08-6) at (-\w*8/16,\y6) {$\frac 13$};
\node[fill=green!0] (A09-6) at (-\w*7/16,\y6) {$\grfrc{\frac 4{11}}$};
\node[fill=yellow!0] (A10-6) at (-\w*6/16,\y6) {$\frac 38$};
\node[fill=green!0] (A11-6) at (-\w*5/16,\y6) {$\grfrc{\frac 5{13}}$};
\node[fill=yellow!0] (A12-6) at (-\w*4/16,\y6) {$\frac 25$};
\node[fill=green!0] (A13-6) at (-\w*3/16,\y6) {$\grfrc{\frac 5{12}}$};
\node[fill=yellow!0] (A14-6) at (-\w*2/16,\y6) {$\frac 37$};
\node[fill=green!0] (A15-6) at (-\w*1/16,\y6) {$\grfrc{\frac 49}$};

\node[fill=yellow!0] (A16-6) at (0,\y6) {$\frac 12$};
\node[fill=green!0] (A17-6) at (\w*1/16,\y6) {$\grfrc{\frac 59}$};
\node[fill=yellow!0] (A18-6) at (\w*2/16,\y6) {$\frac 47$};
\node[fill=green!0] (A19-6) at (\w*3/16,\y6) {$\grfrc{\frac 7{12}}$};
\node[fill=yellow!0] (A20-6) at (\w*4/16,\y6) {$\frac 35$};
\node[fill=green!0] (A21-6) at (\w*5/16,\y6) {$\grfrc{\frac 8{13}}$};
\node[fill=yellow!0] (A22-6) at (\w*6/16,\y6) {$\frac 58$};
\node[fill=green!0] (A23-6) at (\w*7/16,\y6) {$\grfrc{\frac 7{11}}$};
\node[fill=yellow!0] (A24-6) at (\w*8/16,\y6) {$\frac 23$};
\node[fill=green!0] (A25-6) at (\w*9/16,\y6) {$\grfrc{\frac 7{10}}$};
\node[fill=yellow!0] (A26-6) at (\w*10/16,\y6) {$\frac 57$};
\node[fill=green!0] (A27-6) at (\w*11/16,\y6) {$\grfrc{\frac 8{11}}$};
\node[fill=yellow!0] (A28-6) at (\w*12/16,\y6) {$\frac 34$};
\node[fill=green!0] (A29-6) at (\w*13/16,\y6) {$\grfrc{\frac 7{9}}$};
\node[fill=yellow!0] (A30-6) at (\w*14/16,\y6) {$\frac 45$};
\node[fill=green!0] (A31-6) at (\w*15/16,\y6) {$\grfrc{\frac 5{6}}$};
\node[fill=yellow!0] (A32-6) at (\w*16/16,\y6) {$\frac 11$};

\draw[gray](A00-1) -- (A00-2);
\draw[gray] (A00-1) -- (A16-2);
\draw[gray] (A32-1) -- (A16-2);
\draw[gray] (A32-1) -- (A32-2);

\draw[gray](A00-2) -- (A00-3);
\draw[gray](A00-2) -- (A08-3);
\draw[gray] (A16-2) -- (A08-3);
\draw[gray] (A16-2) -- (A16-3);
\draw[gray] (A16-2) -- (A24-3);
\draw[gray] (A32-2) -- (A24-3);
\draw[gray] (A32-2) -- (A32-3);

\draw[gray](A00-3) -- (A00-4);
\draw[gray](A00-3) -- (A04-4);
\draw[gray](A08-3) -- (A04-4);
\draw[gray](A08-3) -- (A08-4);
\draw[gray](A08-3) -- (A12-4);
\draw[gray] (A16-3) -- (A12-4);
\draw[gray] (A16-3) -- (A16-4);
\draw[gray] (A16-3) -- (A20-4);
\draw[gray] (A24-3) -- (A20-4);
\draw[gray] (A24-3) -- (A24-4);
\draw[gray] (A24-3) -- (A28-4);
\draw[gray] (A32-3) -- (A28-4);
\draw[gray] (A32-3) -- (A32-4);

\draw[gray](A00-4) -- (A00-5);
\draw[gray](A00-4) -- (A02-5);
\draw[gray](A04-4) -- (A02-5);
\draw[gray](A04-4) -- (A04-5);
\draw[gray](A04-4) -- (A06-5);
\draw[gray](A08-4) -- (A06-5);
\draw[gray](A08-4) -- (A08-5);
\draw[gray](A08-4) -- (A10-5);
\draw[gray](A12-4) -- (A10-5);
\draw[gray](A12-4) -- (A12-5);
\draw[gray](A12-4) -- (A14-5);
\draw[gray] (A16-4) -- (A14-5);
\draw[gray] (A16-4) -- (A16-5);
\draw[gray] (A16-4) -- (A18-5);
\draw[gray] (A20-4) -- (A18-5);
\draw[gray] (A20-4) -- (A20-5);
\draw[gray] (A20-4) -- (A22-5);
\draw[gray] (A24-4) -- (A22-5);
\draw[gray] (A24-4) -- (A24-5);
\draw[gray] (A24-4) -- (A26-5);
\draw[gray] (A28-4) -- (A26-5);
\draw[gray] (A28-4) -- (A28-5);
\draw[gray] (A28-4) -- (A30-5);
\draw[gray] (A32-4) -- (A30-5);
\draw[gray] (A32-4) -- (A32-5);

\draw[gray](A00-5) -- (A00-6);
\draw[gray](A00-5) -- (A01-6);
\draw[gray](A02-5) -- (A01-6);
\draw[gray](A02-5) -- (A02-6);
\draw[gray](A02-5) -- (A03-6);
\draw[gray](A04-5) -- (A03-6);
\draw[gray](A04-5) -- (A04-6);
\draw[gray](A04-5) -- (A05-6);
\draw[gray](A06-5) -- (A05-6);
\draw[gray](A06-5) -- (A06-6);
\draw[gray](A06-5) -- (A07-6);
\draw[gray](A08-5) -- (A07-6);
\draw[gray](A08-5) -- (A08-6);
\draw[gray](A08-5) -- (A09-6);
\draw[gray](A10-5) -- (A09-6);
\draw[gray](A10-5) -- (A10-6);
\draw[gray](A10-5) -- (A11-6);
\draw[gray](A12-5) -- (A11-6);
\draw[gray](A12-5) -- (A12-6);
\draw[gray](A12-5) -- (A13-6);
\draw[gray](A14-5) -- (A13-6);
\draw[gray](A14-5) -- (A14-6);
\draw[gray](A14-5) -- (A15-6);
\draw[gray] (A16-5) -- (A15-6);
\draw[gray] (A16-5) -- (A16-6);
\draw[gray] (A16-5) -- (A17-6);
\draw[gray] (A18-5) -- (A17-6);
\draw[gray] (A18-5) -- (A18-6);
\draw[gray] (A18-5) -- (A19-6);
\draw[gray] (A20-5) -- (A19-6);
\draw[gray] (A20-5) -- (A20-6);
\draw[gray] (A20-5) -- (A21-6);
\draw[gray] (A22-5) -- (A21-6);
\draw[gray] (A22-5) -- (A22-6);
\draw[gray] (A22-5) -- (A23-6);
\draw[gray] (A24-5) -- (A23-6);
\draw[gray] (A24-5) -- (A24-6);
\draw[gray] (A24-5) -- (A25-6);
\draw[gray] (A26-5) -- (A25-6);
\draw[gray] (A26-5) -- (A26-6);
\draw[gray] (A26-5) -- (A27-6);
\draw[gray] (A28-5) -- (A27-6);
\draw[gray] (A28-5) -- (A28-6);
\draw[gray] (A28-5) -- (A29-6);
\draw[gray] (A30-5) -- (A29-6);
\draw[gray] (A30-5) -- (A30-6);
\draw[gray] (A30-5) -- (A31-6);
\draw[gray] (A32-5) -- (A31-6);
\draw[gray] (A32-5) -- (A32-6);

\end{tikzpicture}
\caption{The first six levels of the Pascal triangle with memory, with labels $\Sigma_0,\Sigma_1,\ldots,\Sigma_5$.
The new mediants are shown in green bold-face. 
}
\label{Pascal}
\end{figure}
\hfill\mbox{}


The set
\begin{align*}
   \Sigma_Q  &:=  \{ f\in \QQ\cap (0,1): c(f)\le Q\} \cup \{0,1\} \\  &\phantom{:}=  
    \{ f\in \QQ \cap (0,1): h(f) \le Q+ 1\} \cup \{ 0,1\},\quad Q\ge 0,
\end{align*}
has cardinality $\#\Sigma_Q =2^Q +1$, and
$\Sigma_Q$ contains
precisely all rational labels of vertices at level~$Q$ 
in the Pascal triangle with memory, 
depicted in~Figure~\ref{Pascal}. We also denote $\Sigma_Q^*:=\Sigma_Q \setminus \{ 0\}$.

The following remarkable connection between 
the Stern diatomic sequence 
\[(S_n)_{n\ge 0} = (0, 1, 1, 2, 1, 3, 2, 3, 1, 4, 3, 5,2,\dots),\] 
defined by
\begin{equation*}
   S_0 :=0,\ S_1 :=1,\ S_{2n}:=S_n, \ \text{and}\  S_{2n+1}:=S_n+S_{n+1},
\end{equation*} 
and the Pascal triangle with memory is well known, but is worth mentioning.

\begin{remark}\label{Stern-sequence}
The sequence $(S_n)_{n\ge 2}$ is obtained by concatenating, 
for $j=0,1,\dots$, the denominators of the elements of 
$\Sigma_j^*$, arranged in increasing order, where the 
$j$-th set contributes precisely the terms with indices 
$2^j+1,\dots,2^{j+1}$.

\end{remark}

For $Q\ge 1$, we partition $\Sigma_Q$ as 
\begin{equation*}
   \Sigma_Q =\Sigma_Q^{(n)} \cup \Sigma_Q^{(o)},
\end{equation*}
where
\begin{equation}\label{sigmanew}
   \Sigma_Q^{(n)} =\{f\in \QQ \cap (0,1): c(f)=Q\} 
\end{equation}
represents the ``\textit{new stuff}'' at level $Q$ in the Pascal triangle with memory, while
\begin{equation}\label{sigmaold}
   \Sigma_Q^{(o)} =\{ f\in \QQ \cap (0,1): c(f) \le Q-1\} \cup \{ 0,1\} =\Sigma_{Q-1}
\end{equation}
represents the ``\textit{old stuff}'' 
or ``\textit{memory}'' at level $Q$. 
Note the cardinalities:
\begin{align*}
   \# \Sigma_Q^{(n)} =2^{Q-1}\ \  \text{ and } \ \ \# \Sigma_Q^{(o)} =2^{Q-1}+1.
\end{align*}
For example,
\begin{align*}
   \Sigma_4 & =\bigg\{ \frac{0}{1},\frac{1}{5},\frac{1}{4},\frac{2}{7},\frac{1}{3},\frac{3}{8}, 
    \frac{2}{5},\frac{3}{7},\frac{1}{2},\frac{4}{7},\frac{3}{5},\frac{5}{8},\frac{2}{3}, 
    \frac{5}{7}, \frac{3}{4},\frac{4}{5},\frac{1}{1}\bigg\} , \\
   \Sigma_4^{(n)} & = \bigg\{ \frac{1}{5}, \frac{2}{7}, \frac{3}{8}, \frac{3}{7}, \frac{4}{7},
    \frac{5}{8}, \frac{5}{7}, \frac{4}{5}\bigg\} ,\quad\Sigma_4^{(o)}
    =\bigg\{ \frac{0}{1},
    \frac{1}{4},\frac{1}{3},\frac{2}{5}, \frac{1}{2},\frac{3}{5}, \frac{2}{3},\frac{3}{4},\frac{1}{1}\bigg\}.
\end{align*}

When the rationals $0\le r/s < r^\prime/s^\prime \le 1$
are linked in the Farey graph (that is, \mbox{$r^\prime s-rs^\prime =1$}), we define
\begin{equation*}
   \frac{r}{s} \boxplus \frac{r^\prime}{s^\prime} :=\frac{r+r^\prime}{s+s^\prime}.
\end{equation*}

\hfill
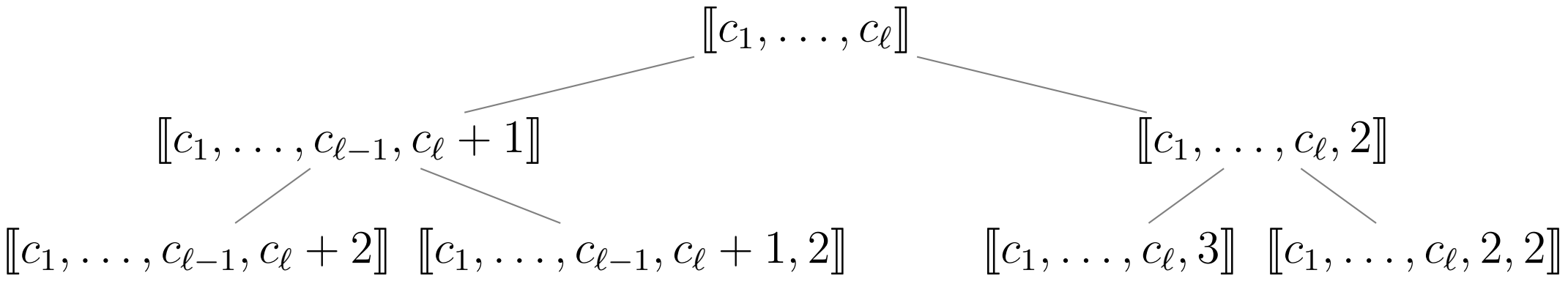
\begin{figure}
\tikzmath{\y0 =0; \y1=-1; \y2 =-2; \y3=-3; \y4 =-4; \y5=-5;
\w = 5.5;
} 

\begin{tikzpicture}[every node/.style={font=\large, inner sep=1pt}, level distance=1.05mm, sibling distance=1mm]

\node (A04-0) at (0,\y0) {$\bbraket{c_1,\dots,c_{\ell}}$};

\node (A02-1) at (-\w*3/4,\y1) {$\bbraket{c_1,\dots,c_{\ell-1},c_{\ell}+1}$};
\node (A06-1) at (\w*3/4,\y1) {$\bbraket{c_1,\dots,c_{\ell},2}$};

\node (A01-2) at (-\w*4/4,\y2) {$\bbraket{c_1,\dots,c_{\ell-1},c_{\ell}+2}$};
\node (A03-2) at (-\w*1.14/4,\y2) {$\bbraket{c_1,\dots,c_{\ell-1},c_{\ell}+1,2}$};
\node (A05-2) at (\w*2/4,\y2) {$\bbraket{c_1,\dots,c_{\ell},3}$};
\node (A07-2) at (\w*4/4,\y2) {$\bbraket{c_1,\dots,c_{\ell},2,2}$};

\draw[gray] (A04-0) -- (A02-1);
\draw[gray] (A04-0) -- (A06-1);

\draw[gray] (A02-1) -- (A01-2);
\draw[gray] (A02-1) -- (A03-2);
\draw[gray] (A06-1) -- (A05-2);
\draw[gray] (A06-1) -- (A07-2);

\end{tikzpicture}
\caption{
The local structure of the Farey tree with labels in the
negative continued fraction representation.
}
\label{Fareylocal}
\end{figure}
\hfill\mbox{}

\begin{lemma}\label{LemmaBinaryTree}
The graph with vertices $\bigcup_{Q\ge 1} \Sigma_Q^{(n)}$ 
and edges connecting the vertices 
labeled by $\Sigma_Q^{(n)}$ with those labeled by $\Sigma_{Q+1}^{(n)}$ 
is a binary tree,
whose local structure is illustrated in Figure~\ref{Fareylocal}.
\end{lemma}

\begin{proof}
We show that every vertex has precisely two children.
Setting
\begin{equation*}
   \frac{p_i}{q_i}=\frac{p_i(c_1,\dots,c_i)}{q_i(c_1,\dots,c_i)} 
   := [[c_1,\dots,c_i]],
\end{equation*}
the two children of $[[c_1,\dots,c_\ell]]$ are
$[[c_1,\dots,c_{\ell-1},c_\ell+1]]$
and $[[c_1,\dots,c_\ell,2]]$, both of $c$-value $c(f)+1$.
Indeed, the corresponding mediant identities are
\begin{align*}
   [[c_1,\dots,c_{\ell-1},c_\ell+1]]
   \boxplus [[c_1,\dots,c_\ell]]
   &=
   [[c_1,\dots,c_{\ell-1},c_\ell+1,2]],\\
   [[c_1,\dots,c_\ell]]
   \boxplus [[c_1,\dots,c_\ell,2]]
   &=
   [[c_1,\dots,c_\ell,3]].
\end{align*}
In the first equality, the denominators on both sides
coincide, since
\begin{align*}
   q_\ell (c_1,\dots, c_{\ell-1},c_\ell+1) +q_\ell (c_1,\dots,c_\ell) & =
   (c_\ell+1)q_{\ell-1}-q_{\ell-2} +c_\ell q_{\ell-1}-q_{\ell-2} \\
   &  
   =(2c_\ell+1)q_{\ell-1}-2q_{\ell-2} \\
   & =2\big((c_\ell+1)q_{\ell-1} -q_{\ell-2}\big)-q_{\ell-1} \\
   & =2q_\ell (c_1,\dots,c_{\ell-1},c_\ell+1)-q_{\ell-1} \\ &
   =q_{\ell+1}(c_1,\dots,c_{\ell-1},c_\ell+1,2),
\end{align*}
while in the second equality they coincide because
\begin{align*} 
q_\ell (c_1,\ldots,c_\ell) +
q_{\ell+1} (c_1,\ldots,c_{\ell},2) & 
  = q_\ell +2q_\ell -q_{\ell-1} 
  \\ & =3q_\ell -q_{\ell-1} \\
  & =q_{\ell+1} (c_1,\ldots,c_\ell,3).
\end{align*}
The corresponding numerator identities follow in exactly
the same way. 
Since these mediants are reduced fractions, 
$f$ is linked in the Farey array with each of the two children.

Finally, every nonroot word has a unique parent: a final
digit $2$ is deleted, whereas a final digit greater than $2$
is decreased by one. Thus every nonroot vertex has exactly
one parent, and the two mediant identities above establish
the two child edges. Hence the graph is a binary tree.
\end{proof}

\subsection{The non-deformed Stern-Brocot index}

\begin{definition}\label{Defition_ClassicalValence}
   Suppose that $f=r/s\in\Sigma_Q\cap(0,1)$ and $Q\ge c(f)$. 
Let 
$f^\prime =r^\prime/s^\prime$ and $f^{\prime\prime}=
r^{\prime\prime}/s^{\prime\prime}$ 
be the predecessor and, respectively, the successor of $f$ 
(that is, $f'<f<f''$ and $f',f$, and~$f''$ are consecutive in $\Sigma_Q$). 
We let the positive integer $\ov_Q (f)$, 
defined by~\eqref{equation_DefinitionValence},
be called the \emph{index} or \emph{valence} of $f$
(at level $Q$).
\end{definition}
Table~\ref{TableValences34Classic} shows the classical indices from levels $3$ and $4$.
Note that at any level $Q\ge 1$, in the extended tree,
the neighbors of the fraction $1/1$ are
$Q/(Q+1)$ and $(Q+2)/(Q+1)$, so that we let $\ov_Q(1/1):=2Q+2$.
Note also that $\ov_Q (1/2)=2Q-1$ for every $Q\ge 1$.

\begin{proposition}\label{Proposition_ClassicalValence}
For every interior fraction $f$ and every $Q\ge c(f)$,
\begin{equation}\label{equation_classicalindex}
   \ov_Q(f)=2Q+1-2c(f).
\end{equation}
\end{proposition}
\begin{proof}
At its birth level $Q=c(f)$, the fraction $f$ is the mediant of its two old neighbors, 
so its index is $1$. If its neighbors at level $Q$ have denominators $s',s''$, 
then its neighbors at level $Q+1$ have denominators $s'+s$ and $s+s''$. 
The index therefore increases by $2$ at each step, 
proving the formula by induction on $Q$.
\end{proof}

\begin{table}[tbp]
\centering
\caption{All classical indices at levels $3$ and $4$.}
\label{TableValences34Classic}
\setlength{\tabcolsep}{8pt}
\renewcommand{\arraystretch}{1.1} 
\begin{tabular}{@{}c*{16}{c}@{}}
\toprule
\text{$f$}
& $\frac{1}{5}$ & $\frac{1}{4}$ & $\frac{2}{7}$ & $\frac{1}{3}$ & $\frac{3}{8}$ & $\frac{2}{5}$
& $\frac{3}{7}$ & $\frac{1}{2}$ & $\frac{4}{7}$ & $\frac{3}{5}$ & $\frac{5}{8}$ & $\frac{2}{3}$
& $\frac{5}{7}$ & $\frac{3}{4}$ & $\frac{4}{5}$ & $\frac{1}{1}$\\
\midrule
$\ov_3(f)$
& & $1$& & $3$ & & $1$
& & $5$ & & $1$ & & $3$
& & $1$ & & $8$\\[4pt]
$\ov_4(f)$
& $1$ & $3$ & $1$ & $5$ & $1$ & $3$
& $1$ & $7$ & $1$ & $3$ & $1$ & $5$
& $1$ & $3$ & $1$ & $10$\\
\bottomrule
\end{tabular}
\end{table}

The following statement is known in various formulations. For instance, it appears in the setting of the Stern sequence in \cite[Thm.~1.15]{Bac2010}.
\begin{proposition}\label{explicitformula}
For any rational $f=?^{-1} (2^a b/2^Q)\in \Sigma_{Q} \setminus \{ 0,1\}$
with $a,b\in\ZZ_{\ge 0}$, $b$ odd, we have
\begin{align*}
\ov_{Q} (f) = 1+2a.
\end{align*}
\end{proposition}

\begin{proof}
Since $b$ is odd, $f$ is born at level $Q-a$, that is, $c(f) = Q-a$.
Now~\eqref{equation_classicalindex} gives $\ov_Q(f)=2Q+1-2(Q-a) = 1+2a$.
\end{proof}

Recall that the elements of $\Sigma_Q$ are
equidistributed with respect to the
measure $d?$, 
that is (cf., e.g., \cite[Theorem 1.7]{BI2009}),
\begin{equation}\label{eq:counting1}
\lim\limits_Q 2^{-Q} \# (\Sigma_Q \cap [0,x]) 
=?(x)\ \ \text{ for all } x\in [0,1].
\end{equation}

The previous proposition shows that the analogue of~\eqref{eq:counting1} holds with the counting 
function replaced by the index function.
Note first that it is plain to show, as \mbox{in~\cite[Theorem 1]{HS2004}}
and~\cite[Proposition 1.3]{ABCZ2027}, that
\begin{equation}\label{IndexSumI}
\sum\limits_{f\in \Sigma_{Q}^*} \ov_{Q} (f) =3\cdot 2^Q -1.
\end{equation}

It is now easy to prove that the function 
$\ov_Q$ is also equidistributed with respect to the
measure $d?$ as $Q\rightarrow \infty$.

\begin{proposition}\label{indexdistribution} 
For every $r\in\RR$ and every $x\in[0,1]$, we have
\begin{align*}
   \lim_{Q\to\infty} \frac{\sum\limits_{f\in\Sigma_Q^*\cap[0,x]}
   \ov_Q(f)^r}
    {\sum\limits_{f\in\Sigma_Q^*}\ov_Q(f)^r}
     =?(x).
\end{align*}
\end{proposition}
\begin{proof} 
Denote
\begin{align*}
   C_r := \sum_{a=0}^{\infty}\frac{(2a+1)^r}{2^{a+1}},
\end{align*}
with $C_1=3$.
For fixed $r\in\mathbb{R}$, this series converges and $C_r>0$.
By Proposition~\ref{explicitformula} and the monotonicity of the question mark function, 
we obtain
\begin{align*}
   U_Q(x) &:=\sum_{f\in\Sigma_Q^*\cap[0,x]}\ov_Q(f)^r\\
          &\phantom{:} =\sum_{a=0}^{Q-1}(2a+1)^r
          \left(\left\lfloor\frac{2^Q ?(x)}{2^a}\right\rfloor
                -\left\lfloor\frac{2^Q ?(x)}{2^{a+1}}\right\rfloor
          \right)
          +\begin{cases}
             0, &\text{ if $0\le x <1$;}\\
             (2Q+2)^r, &\text{ if $x=1$.}
          \end{cases}
\end{align*}
Consequently, since $\lfloor y\rfloor = y + O(1)$,
\begin{align*}
   U_Q(x) 
   &= 2^Q ?(x) \sum_{a=0}^{Q-1}\frac{(2a+1)^r}{2^{a+1}}
            +O_r\left(\sum_{a=0}^{Q-1}(2a+1)^r
            + (2Q+2)^r\right)\\
  &= 2^Q ?(x) \sum_{a=0}^{Q-1}\frac{(2a+1)^r}{2^{a+1}}
            +O_r\left((Q+1)^{1+\max(r,0)}\right).       
\end{align*}

Since the series defining $C_r$ converges exponentially fast, we have
\begin{align*}
   2^Q ?(x)\sum_{a=Q}^{\infty} \frac{(2a+1)^r}{2^{a+1}}=o(2^Q).
\end{align*}
Consequently,
\begin{align*}
   U_Q(x) = C_r\,2^Q?(x)+o(2^Q).
\end{align*}
Taking $x=1$ and using $?(1)=1$, we similarly obtain
\begin{align*}
   U_Q(1) = C_r\,2^Q+o(2^Q).
\end{align*}
We conclude that
\begin{align*}
   \lim_{Q\to\infty} \frac{\sum\limits_{f\in\Sigma_Q^*\cap[0,x]} \ov_Q(f)^r}
    {\sum\limits_{f\in\Sigma_Q^*}\ov_Q(f)^r}
    = \lim_{Q\to\infty}\frac{U_Q(x)}{U_Q(1)}
    = ?(x),
\end{align*}
as claimed. 
\end{proof}

The \emph{index of the diatomic Stern sequence} $(S_n)_{n\ge 0}$ 
is the sequence $(\nu_n)_{n \ge 1}$ 
defined by~\eqref{SternSequenceDef}. Remark~\ref{Stern-sequence} 
shows that the sequence $(\nu_n)_{n\ge 3}$ coincides with 
the sequence obtained by concatenating the elements of 
the sets $\{ \ov_Q (f):f\in \Sigma_Q^*\}$, $Q=1,2,3,\ldots$, 
except for $\nu_{2^Q}=\ov_{Q-1}(1/1)+1=2Q+1$, $Q\ge 2$. 
Taking also stock of \eqref{IndexSumI}, we infer
\begin{equation}\label{SternIndexI}
\begin{split}
A_Q &:=  \sum\limits_{n=1}^{2^Q} \nu_n =
\nu_1+\nu_2 +\sum\limits_{f\in \Sigma_1^*} \ov_1 (f)+\cdots + \sum\limits_{f\in \Sigma_{Q-1}^*} \ov_{Q-1}(f) +Q-1 \\
&\phantom{:}=  4 + \sum_{k=1}^{Q-1} (3\cdot 2^k -1+1)
= 4+6\cdot (2^{Q-1}-1)  \\
&\phantom{:}=  3\cdot 2^Q -2 .
\end{split}
\end{equation}


The following proposition gives an exact formula for the 
partial sums of $(\nu_n)_{n\ge 1}$ and their asymptotic behavior.
In particular, it shows that the average value of $\nu_n$ is $3$, as $N\to\infty$.

\begin{proposition}\label{SternIndexAverage}
For every $N\ge 1$, let $wt_H(N)$ denote the number of ones in the binary expansion of $N$. Then
\begin{equation}\label{equation_sum_nu_exact}
   \sum_{n=1}^N\nu_n=3N-2wt_H(N)
   \quad\text{ and }\quad
   \sum_{n=1}^N\nu_n = 3N + O(\log N),
   \ \text{ as } N\longrightarrow\infty.
\end{equation}
\end{proposition}
\begin{proof}
By definition, the diatomic Stern sequence satisfies the recurrence relations
$ S_{2n}=S_n$ and $S_{2n+1}=S_n+S_{n+1}$ for $n\ge 0$.
These imply that 
$\nu_{2n+1}=1$ and $\nu_{2n}=2+\nu_n$
for every~$n\ge 1$.
Thus $\nu_n = 1$ if $n$ is odd and 
$2+\nu_{n/2}$ if $n$ is even.
Repeatedly applying this recurrence yields
\begin{align*}
   \nu_n=1+2v_2(n),
\end{align*}
where $v_2(n)$ is the exponent of $2$ in the prime
factorization of $n$.
It follows that
\begin{align*}
   \sum_{n=1}^N\nu_n &= N+2\sum_{n=1}^Nv_2(n)
   = N+2\sum_{j\ge 1}\left\lfloor\frac{N}{2^j}\right\rfloor.
\end{align*}
Writing the binary representation 
$N = a_0+a_1 2+a_2 2^2+\cdots +a_d 2^d$, where
$a_0,\dots,a_d\in\{0,1\}$, the last expression further yields
\begin{align*}
   \sum_{n=1}^N\nu_n &= N + 2\sum_{j=1}^d\sum_{k=j}^d
       a_k 2^{k-j}\\
   &= N + 2\sum_{k=1}^d a_k(2^k-1)\\
   &= N + 2(N-wt_H(N)),
\end{align*}
which gives the first formula in~\eqref{equation_sum_nu_exact}.
Furthermore, since 
\mbox{$1 \le wt_H(N)\le 1+\lfloor\log_2N\rfloor$}, 
the second formula in~\eqref{equation_sum_nu_exact} 
follows from the first.
\end{proof}

The exact formula in~\eqref{equation_sum_nu_exact} also 
explains the dyadic identity~\eqref{SternIndexI} 
(and~\eqref{IndexSumI}, too).
Indeed, \mbox{since~$wt_H(2^Q)=1$,} the identity 
is recovered by taking $N=2^Q$.


Suppose that $f_0 <f'< f
<f''=r''/s''$ are consecutive in $\Sigma_Q$,
with
\begin{align*}
f'=r'/s'=[a_1,\ldots,a_m]\in \Sigma_Q^{(n)},\quad 
a_m \ge 2.
\end{align*}
The fractions
\begin{align*}
f_- :=[a_1,\ldots,a_{m-1}]=r_-/s_-
\quad \mbox{and}\quad
f_+
:=[a_1,\ldots,a_{m-1},a_m -1]=r_+/s_+ 
\end{align*}
belong to $\Sigma_Q^{(o)}$ and 
label the parents of $f'$. 
Furthermore,
$s_- +s_+ =s'$ and $s_-<s_+$ 
(note that $f'\ne 1/2$, since $f<1$), 
and we have
\begin{equation*}
\begin{split}
& f_0 =\begin{cases}
    f_- & \text{if $m$ is odd,} \\
    f_+ & \text{if $m$ is even}
\end{cases} ,\qquad
f =\begin{cases}
  f_+ & \text{if $m$ is odd,} \\
  f_- & \text{if $m$ is even} 
\end{cases} \\
& f'' =
\begin{cases}
    [a_1,\ldots,a_{m-1}+2] & \text{if $m$ is odd 
    and $a_m=2$,} \\
    [a_1,\ldots,a_m-2,2] & \text{if $m$ is odd 
    and $a_m \ge 3$,} \\
    [a_1,\ldots,a_{m-2}+1,a_m] & \text{if $m$ is even
    and $a_{m-1}=1,$} \\
    [a_1,\ldots ,a_{m-1}-1,1,a_m] & \text{if $m$ is even
    and $a_{m-1} \ge 2$} 
\end{cases} .
\end{split}
\end{equation*}
Direct calculations entail
\begin{align*}
 s'' =
 \begin{cases}
 2s_+-s_- =3s_+-s'
&\text{if $m$ is odd,} \\
 2a_m s_- -s_+ =(1+2a_m)s_- -s'
 & \text{if $m$ is even}
    \end{cases} .
\end{align*}

\begin{proposition}[Successor formula]
\label{Proposition_Successor}
All three consecutive fractions $r'/s'<r/s<r''/s''$ 
in $\Sigma_Q$, \mbox{with $0<r/s<1$}, satisfy the following relations:
\begin{equation}\label{equation_Successor}
    s''=\left(1+2\left\lfloor\frac{s'}s\right\rfloor\right)s-s',
 \ \ 
   r''=\left(1+2\left\lfloor\frac{r'}r\right\rfloor\right)r-r',
   \text{ and $\lfloor s^\prime/s\rfloor =\lfloor r^\prime/r\rfloor$.
} 
\end{equation}
\end{proposition}

\begin{proof}
The case $f=r/s\in \Sigma_Q^{(n)}$ is straightforward, since
$s'+s''=s$ and $\lfloor s'/s\rfloor =0$.

Suppose now that $f\in \Sigma_Q^{(o)}$ and $m$ is odd. Then
$f'=r'/s' \in \Sigma_Q^{(n)}$,
$s_0=s_-<s_+ =s$, $\lfloor s'/s\rfloor =
\lfloor (s_0+s)/s\rfloor =1$, and
$s'+s''=3s_+ =3s=(1+ 2\lfloor s'/s\rfloor)s$, as desired.

Next, when $f \in\Sigma_Q^{(o)}$ and $m$ is even,
we have 
\begin{align*}
    s_-=s,\ \  s_+ +s=s_+ +s_- =s',\ \  
   \text{ and }\ \ (a_m-1)s_-\le s_+ <a_m s_-,
\end{align*}
Therefore, 
\begin{align*}
    \lfloor s'/s\rfloor=1+\lfloor s_+/s_- \rfloor =a_m\ \  
   \text{ and }\ \ 
s'+s''=(1+2a_m)s_-=(1+2\lfloor s'/s\rfloor)s, 
\end{align*}
as stated in~\eqref{equation_Successor}.

Finally, we have $r/s-r^\prime/ s^\prime =1/(s^\prime s) < 1/s
\le \operatorname{dist} (r/s,{\mathbb Z})$, which entails 
\mbox{$\lfloor s^\prime/s\rfloor =\lfloor r^\prime/r\rfloor$}.
\end{proof}

\begin{remark}\label{Remark_IndexBcZ}
There is a natural ``continuous'' analogue of 
the first equality in \eqref{equation_Successor}, 
given by the~map
\begin{equation}\label{equation_BcZ2}
   S:(0,\infty)^2 \rightarrow (0,\infty)^2,\qquad
    S(x,y):= \left( y,\left( 1+2\left\lfloor \frac{x}{y}\right\rfloor \right) y-x\right).
\end{equation}
\bigskip
The map $S$ preserves the Lebesgue measure and is injective.
More precisely, its image is 
the set $(0,\infty)^2\setminus\{(x,y):x=y\}$,
and its inverse on this image is given by
\begin{align*}
   S^{-1}(u,v)=
   \left(
      \left(2\left\lceil\frac{v}{u}\right\rceil-1\right)u-v,
      u
   \right).
\end{align*}
Moreover, for each $k\ge 0$, the restriction of $S$ to
\begin{align*}
   C_k:=\left\{(x,y)\in(0,\infty)^2:
       \left\lfloor x/y \right\rfloor=k\right\}
\end{align*}
maps $C_k$ bijectively onto $\widetilde C_{k+1}$, except that
for $k=0$ its image is
$\widetilde C_1\setminus\{(u,v):u=v\}$, where
\begin{align*}
   \widetilde C_k:=
   \left\{(u,v)\in(0,\infty)^2:
       \left\lceil v/u \right\rceil=k\right\},
   \qquad \text{ for } k\ge 1.
\end{align*}
Indeed, if $(x,y)\in C_k$,
and we write $S(x,y)=(S_1(x,y),S_2(x,y))$, then
\begin{align*}
   \frac{S_2(x,y)}{S_1(x,y)}
   =1+2k-\frac{x}{y}\in(k,k+1],
\end{align*}
with the upper endpoint excluded when $k=0$.
On each $C_k$, the Jacobian determinant of~$S$ is equal to $1$.
In particular, we see that $S^2 (C_0)=C_0$, showing that the map $S^2$ is not ergodic.
The map $\pi:(0,\infty)^2 \rightarrow (0,\infty)$, $\pi(x,y):=x/y$, intertwines between $S$ and
the Newman map (for the latter, see~\cite{BI2009} and the note at the end of~\cite{Knu2003}) defined by
\begin{equation}\label{Newman}
   T:(0,\infty)\rightarrow (0,\infty),\qquad
   T(u):=\frac{1}{1+2\lfloor u\rfloor -u},
\end{equation}
meaning that,
\begin{align*}
   \pi \circ S=T\circ \pi .
\end{align*}
Finally, note that
\begin{equation}\label{equation_homogeneity}
   S(tx,ty)=tS(x,y),\ \text{ for } t,x,y\in (0,\infty).
\end{equation}
\end{remark}

\subsection{Canonical \texorpdfstring{$q$}{q}-deformed pairs}
Set $[0]_q=0$ and $[-1]_q=-q^{-1}$. 
For $i\ge 1$ and $c_i \ge 2$, we set
\begin{equation}\label{equationMqc1ci}
    M_q (c_1,\dots,c_i) 
    := \left( \begin{matrix} \q{c_1} & 1 \\ -q^{c_1 -1} & 0 
    \end{matrix} \right) 
    \cdots 
    \left( \begin{matrix} \q{c_i} &  1 \\ -q^{c_i -1 }  & 0 
    \end{matrix} \right).
\end{equation}
For $f_i:=[[c_1,\dots,c_i]]$, we set
\begin{equation}\label{equationfiq}
   \q{f_i} =\frac{R_i}{S_i}
   =\frac{R_i(c_1,\ldots,c_i)}{S_i(c_1,\ldots,c_i)}
    :=\cfrac{q^{c_1-1}}{\q{c_{1}} 
    -\cfrac{q^{c_2-1}}{\ddots 
    -\cfrac{\ddots}{\q{c_{i-1}}
    -\cfrac{q^{c_i-1}}{\q{c_i}}}}}.
\end{equation}
Also, we  set $R_0/S_0=0/1$.
\begin{lemma}\label{Lemma4}
With the notation~\eqref{equationMqc1ci},~\eqref{equationfiq}, 
and $R_0/S_0=0/1$, we have
\begin{equation*} 
   M_q (c_1,\dots ,c_i) =\left( \begin{matrix} S_i & S_{i-1} \\ -R_i & -R_{i-1} 
\end{matrix} \right) \ \  \text{\upshape{ for} $i\ge 1$.}
\end{equation*}
\end{lemma}

\begin{proof}
From
\begin{equation*}
\frac{R_i(c_1,\ldots,c_i)}{S_i(c_1,\ldots,c_i)} 
=\frac{q^{c_1-1}}{[c_1]_q -\cfrac{R_{i-1}(c_2,\ldots,c_i)}{S_{i-1}(c_2,\ldots,c_i)}},
\end{equation*}
we infer
\begin{equation}\label{recurrence}
 \left\{
    \begin{aligned}
R_i(c_1,\ldots,c_i)&=q^{c_1-1} S_{i-1}(c_2,\ldots,c_i), \\[2pt]
S_i(c_1,\ldots,c_i)&=-R_{i-1} (c_2,\ldots,c_i)+[c_1]_q
S_{i-1} (c_2,\ldots,c_i) .
    \end{aligned}
 \right.
\end{equation}
Applying \eqref{recurrence} for both $i$ and $i-1$, we find
\begin{equation*}
\left( \begin{matrix} S_i(c_1,\ldots,c_i)  & S_{i-1}(c_1,\ldots,c_{i-1}) \\
-R_i(c_1,\ldots,c_i) & -R_{i-1} (c_1,\ldots,c_{i-1})
\end{matrix}\right) = M_q(c_1)
\left(\begin{matrix} 
S_{i-1}(c_2,\ldots,c_i) & S_{i-2}(c_2,\ldots,c_{i-1}) \\ 
- R_{i-1}(c_2,\ldots,c_{i}) & -R_{i-2}(c_2,\ldots,c_{i-1}) \end{matrix}\right) .
\end{equation*}
The statement now follows by induction on $i$.
\end{proof}

\begin{corollary}\label{C6}
If $[[c_1,\ldots ,c_i]]_q=R_i/S_i$, $i=1,\ldots,\ell+1$, then
\begin{equation*}
     \left\{
    \begin{aligned}
        S_{\ell+1}&=[c_{\ell+1}]_qS_\ell -q^{c_{\ell+1}-1}S_{\ell-1} ,\\[2pt]
        R_{\ell+1}&=[c_{\ell+1}]_q R_\ell -q^{c_{\ell+1}-1}R_{\ell-1} .
    \end{aligned}
    \right.
\end{equation*}
\end{corollary}

\begin{corollary}\label{C7}
 For all $\ell\ge 1$, we have
 \begin{align*}
   R_{\ell+1}  S_\ell - R_\ell  S_{\ell+1} 
   = q^{c_{\ell+1}-1}  ( R_\ell S_{\ell-1} -R_{\ell-1} S_\ell). 
 \end{align*}
\end{corollary}

\begin{lemma}\label{L5}
For all integers $r\ge 0$, we have
\begin{align*}
   \left( \begin{matrix} \q{2} & 1 \\ -q & 0  \end{matrix} \right)^r 
   =\left( \begin{matrix} 1+q & 1 \\ -q & 0 \end{matrix}\right)^r 
   =\left( \begin{matrix} \q{r+1} & \q{r} \\ -q \q{r} & -q \q{r-1} \end{matrix} \right).
\end{align*}
\end{lemma}

\begin{proof}
For $r=0$, use $\q{0}:=0$ and $\q{-1}:=-1/q$.
For $r\ge 1$, the proof follows by induction on $r$.
\end{proof}

\begin{definition}
When $f < f^\prime$ are linked in the Farey graph and $\q{f} =R/S$,
$\q{f^\prime} =R^\prime/S^\prime$, we consider
\begin{equation*}
   \Delta_{q;f,f^\prime} := R^\prime S-RS^\prime.
\end{equation*}
\end{definition}
\hfill
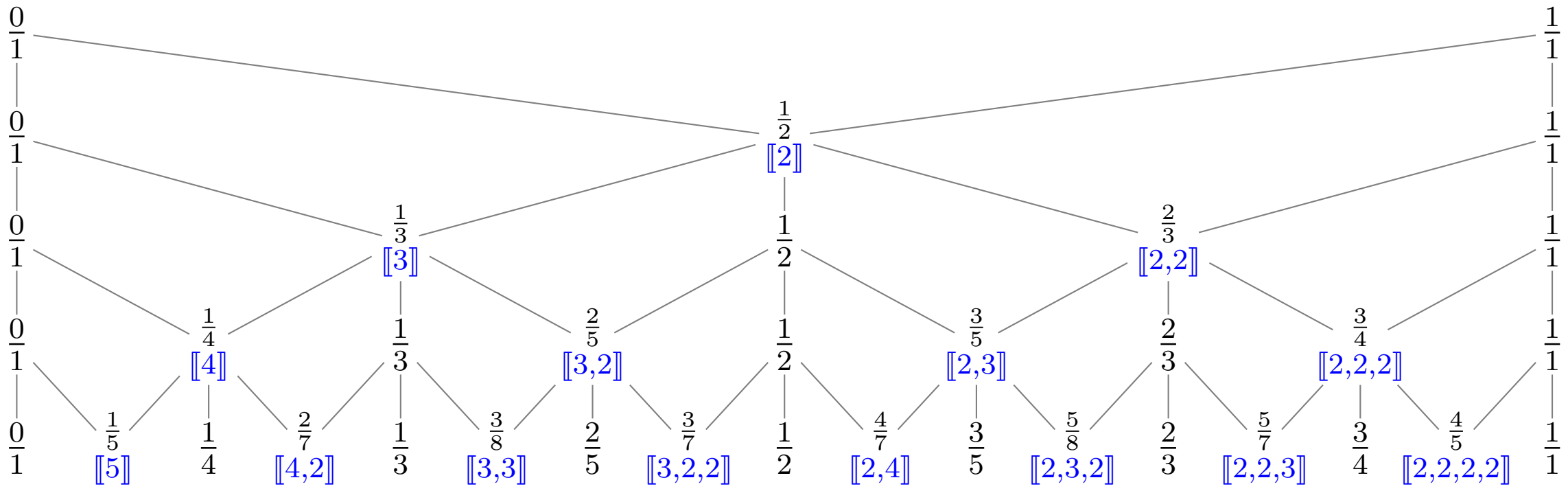
\begin{figure}
\tikzmath{\y1 =0; \y2=-1; \y3 =-2; \y4=-3; \y5 =-4; \y6=-5;
\w = 7.4;
} 

\begin{tikzpicture}[every node/.style={font=\large, inner sep=1pt}, level distance=1.05mm, sibling distance=1mm]

\node (A00-1) at (-\w,\y1) {$\frac 01$};
\node (A32-1) at (\w,\y1) {$\frac  11$};

\node (A00-2) at (-\w,\y2) {$\frac 01$};
\node (A16-2) at (0,\y2) {$\nolf{\frac 12}{2}$};
\node (A32-2) at (\w,\y2) {$\frac  11$};

\node (A00-3) at (-\w,\y3) {$\frac 01$};
\node (A08-3) at (-\w/2,\y3) {$\nolf{\frac 13}{3}$};
\node (A16-3) at (0,\y3) {$\frac 12$};


\node (A24-3) at (\w/2,\y3) {$\nolf{\frac 23}{2,2}$};
\node (A32-3) at (\w,\y3) {$\frac  11$};

\node (A00-4) at (-\w,\y4) {$\frac 01$};
\node (A04-4) at (-\w*3/4,\y4) {$\nolf{\frac 14}{4}$};
\node (A08-4) at (-\w/2,\y4) {$\frac 13$};
\node (A12-4) at (-\w/4,\y4) {$\nolf{\frac 25}{3,2}$};
\node (A16-4) at (0,\y4) {$\frac 12$};
\node (A20-4) at (\w/4,\y4) {$\nolf{\frac 35}{2,3}$};
\node (A24-4) at (\w/2,\y4) {$\frac 23$};
\node (A28-4) at (\w*3/4,\y4) {$\nolf{\frac 34}{2,2,2}$};
\node (A32-4) at (\w,\y4) {$\frac  11$};

\node (A00-5) at (-\w*8/8,\y5) {$\frac 01$};
\node (A02-5) at (-\w*7/8,\y5) {$\nolf{\frac 15}{5}$};
\node (A04-5) at (-\w*6/8,\y5) {$\frac 14$};
\node (A06-5) at (-\w*5/8,\y5) {$\nolf{\frac 27}{4,2}$};
\node (A08-5) at (-\w*4/8,\y5) {$\frac 13$};
\node (A10-5) at (-\w*3/8,\y5) {$\nolf{\frac 38}{3,3}$};
\node (A12-5) at (-\w*2/8,\y5) {$\frac 25$};
\node (A14-5) at (-\w*1/8,\y5) {$\nolf{\frac 37}{3,2,2}$};
\node (A16-5) at (0,\y5) {$\frac 12$};
\node (A18-5) at (\w*1/8,\y5) {$\nolf{\frac 47}{2,4}$};
\node (A20-5) at (\w*2/8,\y5) {$\frac 35$};
\node (A22-5) at (\w*3/8,\y5) {$\nolf{\frac 58}{2,3,2}$};
\node (A24-5) at (\w*4/8,\y5) {$\frac 23$};
\node (A26-5) at (\w*5/8,\y5) {$\nolf{\frac 57}{2,2,3}$};
\node (A28-5) at (\w*6/8,\y5) {$\frac 34$};
\node (A30-5) at (\w*7/8,\y5) {$\nolf{\frac 45}{2,2,2,2}$};
\node (A32-5) at (\w*8/8,\y5) {$\frac 11$};

\draw[gray](A00-1) -- (A00-2);
\draw[gray,-, shorten >= -1pt] (A00-1) -- (A16-2);
\draw[gray,-, shorten >= -1pt] (A32-1) -- (A16-2);
\draw[gray] (A32-1) -- (A32-2);

\draw[gray](A00-2) -- (A00-3);
\draw[gray,-, shorten >= -3pt](A00-2) -- (A08-3);
\draw[gray,-, shorten >= -3pt] (A16-2) -- (A08-3);
\draw[gray] (A16-2) -- (A16-3);
\draw[gray,-, shorten >= -3pt] (A16-2) -- (A24-3);
\draw[gray,-, shorten >= -3pt] (A32-2) -- (A24-3);
\draw[gray] (A32-2) -- (A32-3);

\draw[gray](A00-3) -- (A00-4);
\draw[gray,-, shorten >= -3pt](A00-3) -- (A04-4);
\draw[gray,-, shorten >= -3pt](A08-3) -- (A04-4);
\draw[gray](A08-3) -- (A08-4);
\draw[gray,-, shorten >= -6pt](A08-3) -- (A12-4);
\draw[gray,-, shorten >= -6pt] (A16-3) -- (A12-4);
\draw[gray] (A16-3) -- (A16-4);
\draw[gray,-, shorten >= -6pt] (A16-3) -- (A20-4);
\draw[gray,-, shorten >= -6pt] (A24-3) -- (A20-4);
\draw[gray] (A24-3) -- (A24-4);
\draw[gray,-, shorten >= -8pt] (A24-3) -- (A28-4);
\draw[gray,-, shorten >= -8pt] (A32-3) -- (A28-4);
\draw[gray] (A32-3) -- (A32-4);

\draw[gray](A00-4) -- (A00-5);
\draw[gray,-, shorten >= -5pt](A00-4) -- (A02-5);
\draw[gray,-, shorten >= -5pt](A04-4) -- (A02-5);
\draw[gray](A04-4) -- (A04-5);
\draw[gray,-, shorten >= -8pt](A04-4) -- (A06-5);
\draw[gray,-, shorten >= -8pt](A08-4) -- (A06-5);
\draw[gray](A08-4) -- (A08-5);
\draw[gray,-, shorten >= -8pt](A08-4) -- (A10-5);
\draw[gray,-, shorten >= -8pt](A12-4) -- (A10-5);
\draw[gray](A12-4) -- (A12-5);
\draw[gray,-, shorten >= -8pt](A12-4) -- (A14-5);
\draw[gray,-, shorten >= -8pt] (A16-4) -- (A14-5);
\draw[gray] (A16-4) -- (A16-5);
\draw[gray,-, shorten >= -8pt] (A16-4) -- (A18-5);
\draw[gray,-, shorten >= -8pt] (A20-4) -- (A18-5);
\draw[gray] (A20-4) -- (A20-5);
\draw[gray,-, shorten >= -8pt] (A20-4) -- (A22-5);
\draw[gray,-, shorten >= -8pt] (A24-4) -- (A22-5);
\draw[gray] (A24-4) -- (A24-5);
\draw[gray,-, shorten >= -8pt] (A24-4) -- (A26-5);
\draw[gray,-, shorten >= -8pt] (A28-4) -- (A26-5);
\draw[gray] (A28-4) -- (A28-5);
\draw[gray,-, shorten >= -8pt] (A28-4) -- (A30-5);
\draw[gray,-, shorten >= -8pt] (A32-4) -- (A30-5);
\draw[gray] (A32-4) -- (A32-5);

\end{tikzpicture}
\caption{The first levels of the Farey tree as a subdiagram of 
the Pascal triangle with memory. The new mediant fractions are also expressed as negative continued fractions.
}
\label{Fareytree}
\end{figure}
\hfill\mbox{}

\begin{proposition}\label{PropositionDeltaq}
   If $f < f^\prime =[[c_1,\dots ,c_\ell]]$ 
    are consecutive 
    in the row $\Sigma_Q$
    in the Farey graph, then
    \begin{equation*}
       \Delta_{q;f,f^\prime} =q^{c_1+\cdots +c_\ell -\ell}.
    \end{equation*}
\end{proposition}

\begin{proof}
Analyzing the binary tree described 
in~Figures~\ref{Fareylocal} 
and~\ref{Fareytree},
we notice that only two types of situations can occur, as follows.

\emph{Case 1.} 
$f=[[ c_1,\dots, c_{\ell-1},c_\ell +1, 2_{m}]] < 
f^\prime =[[c_1,\dots,c_\ell]]$
for some $m\ge 0$.\footnote{Here $2_m$ is a string of 
$m$ consecutive $2$'s, as defined in~\eqref{equation_2_m}.}
We have:
\begin{align*}
   M_q (c_1,\dots,c_{\ell-1},c_\ell +1,2_{m}) 
   &=
   M_q(c_1,\dots,c_{\ell})
   \left( \begin{matrix} \q{c_\ell} & 1 \\ -q^{c_\ell-1} & 0 \end{matrix}\right)^{-1}
   \left( \begin{matrix} \q{c_\ell +1} & 1 \\ -q^{c_\ell} & 0 \end{matrix} \right) 
   \left( \begin{matrix} \q{2} & 1 \\ -q & 0 \end{matrix} \right)^m \\ 
   &= 
   \left( \begin{matrix} S_\ell & S_{\ell -1} \\ -R_\ell & 
      -R_{\ell-1} \end{matrix}\right) 
   \left( \begin{matrix} q & 0 \\ 1 & 1 \end{matrix}\right) 
   \left( \begin{matrix} \q{m+1} & \q{m} \\ -q\q{m} & -q\q{m-1} \end{matrix} \right)\\ 
   &= \left( \begin{matrix} qS_\ell +S_{\ell-1} & S_{\ell-1} \\
      -(qR_\ell+R_{\ell-1}) & -R_{\ell-1}\end{matrix}\right)
   \left( \begin{matrix} \q{m+1} & \q{m} \\ -q\q{m} & -q\q{m-1} \end{matrix} \right)\\ 
   &= \left( \begin{matrix} q\q{m+1} S_\ell +S_{\ell-1} & q\q{m} S_\ell+S_{\ell-1} \\
     -(q\q{m+1} R_\ell+R_{\ell-1}) & -(q\q{m} R_\ell + R_{\ell-1} ) \end{matrix} \right).
\end{align*}
By Lemma~\ref{Lemma4}, this entails
\begin{equation*}
  \begin{split}
    \Delta_{q;f,f^\prime} & = R_\ell (q\q{m+1} S_\ell+S_{\ell-1}) 
    -(q\q{m+1} R_\ell+R_{\ell-1}) S_\ell \\
    &= R_\ell S_{\ell-1}-R_{\ell-1} S_\ell
    = \det M_q (c_1,\dots,c_\ell)\\
    &= q^{c_1+\dots +c_\ell -\ell}.
  \end{split}
\end{equation*}

\emph{Case 2.} 
$f=[[c_1,\dots,c_\ell]] < f^\prime =[[c_1,\dots,c_\ell,m]]$ 
for some $m\ge 2$. 
Taking stock on
\begin{equation*}
   M_q (c_1,\dots,c_\ell,m)
   = \left( \begin{matrix} \q{m} S_\ell -q^{m-1} S_{\ell-1} & S_\ell \\
       -(\q{m} R_\ell -q^{m-1} R_{\ell-1}) & -R_{\ell} \end{matrix}\right),
\end{equation*}
we infer
\begin{align*}
   \Delta_{q;f,f^\prime} 
    & = (\q{m} R_\ell-q^{m-1} R_{\ell-1})S_\ell -R_\ell (\q{m} S_\ell -q^{m-1} S_{\ell-1}) \\ 
   & = q^{m-1}(R_\ell S_{\ell-1} -R_{\ell-1}S_\ell)
   =q^{c_1+\cdots +c_\ell+m-(\ell+1)}.
\end{align*}
These conclude the proof of Proposition~\ref{PropositionDeltaq}.
\end{proof}

Calculations with similar flavor as in Proposition \ref{PropositionDeltaq}, using $q$-deformed Farey determinants, have also appeared in \cite{JPT2026}.

\subsection{The local \texorpdfstring{$q$}{q}-index}

\begin{remark}
A careful analysis of the local structure of the Farey tree (see Figure~\ref{Fareylocal})
shows that if $f^\prime < f <f^{\prime\prime}$ are consecutive elements in some set $\Sigma_Q$,
with $f\ne [[2_Q]]$ and $f\ne 1/1$
(in case~\hyperlink{CaseA}{(A)} with $\ell=1$, the empty word means $f^\prime=0/1$):
\begin{itemize}
\setlength{\itemsep}{0pt}
    \setlength{\parskip}{7pt}
    \setlength{\parsep}{0pt} 
    \item[(A)]\hypertarget{CaseA}{}
    $f^\prime=[[c_1,\dots,c_{\ell-1}]] <
    f = [[c_1,\dots,c_{\ell-1} ,c_\ell]] <
    f^{\prime\prime}=[[c_1,\dots,c_{\ell-1},c_\ell-1]]$, $c_\ell \ge 3$.

    \item[(B)]\hypertarget{CaseB}{}
    $f^\prime
    =[[c_1,\dots,c_\ell,2_{m-1}]]< f
    =[[c_1,\dots,c_\ell,2_m]]
    < f^{\prime\prime} = [[c_1,\dots,c_{\ell-1},c_\ell -1]]$, $c_\ell \ge 3$,

    \item[(C)]\hypertarget{CaseC}{}
    $f^\prime =[[c_1,\dots,c_{\ell-1}, 
    c_\ell +1 ,2_m]] <
    f =[[c_1,\dots,c_\ell]] <
    f^{\prime\prime} =[[c_1,\dots,c_\ell,2+m]]$,
    with $m=Q-c(f)-1 \ge 0$.
\end{itemize}
\noindent
The situation 
$f^\prime =[[2_{\ell-1},3,2_{Q-1-\ell}]] 
< f=[[2_\ell]] < f^{\prime\prime}
= [[2_\ell,Q+1-\ell]]$,
$1\le \ell \le Q-1$ 
is treated as part of case~\hyperlink{CaseC}{(C)}.
The two remaining fractions, $f=[[2_Q]]$ and $f=1/1$, are treated in the examples below.
\end{remark}

\begin{theorem}\label{Theorem1}
Let $Q\ge 1$.
If $f^{\prime} < f < f^{\prime\prime}$ are consecutive elements in $\Sigma_Q$
and $\q{f^\prime}=R^\prime/S^\prime$,
$\q{f^{\prime\prime}}=R^{\prime\prime}/S^{\prime\prime}$, then
\begin{equation*}
   R^{\prime\prime} S^\prime-R^\prime S^{\prime\prime} =
     \begin{cases}
         q^{c_1+\cdots+c_\ell-\ell-1} \q{1}, & 
         \text{in {\upshape{case~\hyperlink{CaseA}{(A)}}} and in
         {\upshape{case~\hyperlink{CaseB}{(B)}}};} \\[4pt]
         q^{c_1+\cdots+c_\ell-\ell} \q{2m+3}, & 
         \text{in {\upshape{case~\hyperlink{CaseC}{(C)}}}. }
     \end{cases}
\end{equation*}
In particular, in {\upshape{cases~\hyperlink{CaseA}{(A)}}} and {\upshape{\hyperlink{CaseB}{(B)}}}, 
$f\in \Sigma_Q^{(n)}$, 
while in {\upshape{case~\hyperlink{CaseC}{(C)}}}, \mbox{$f\in \Sigma_Q^{(o)}$}.
\end{theorem}

\begin{proof}
In case~\hyperlink{CaseA}{(A)} with $\ell=1$, 
we have: $f^\prime = 0/1$, $R^\prime = 0$, 
$S^\prime = 1$,
and the claim follows. 
For $\ell\ge2$, we have:
\begin{equation*}
   \frac{R^\prime}{S^\prime} =\frac{R_{\ell-1}}{S_{\ell-1}} \quad \text{and} \quad
   \frac{R^{\prime\prime}}{S^{\prime\prime}} =
   \frac{\q{c_\ell-1} R_{\ell-1} -q^{c_\ell-2} R_{\ell-2}}{\q{c_\ell-1} S_{\ell-1} 
   -q^{c_\ell-2} S_{\ell-2}},
\end{equation*}
which entail
\begin{align*}
   R^{\prime\prime} S^\prime -R^\prime S^{\prime\prime} 
   &= (\q{c_\ell-1} R_{\ell-1} -q^{c_ \ell -2} R_{\ell-2})S_{\ell-1} 
      -R_{\ell-1}(\q{c_\ell-1} S_{\ell-1}-q^{c_\ell-2} S_{\ell-2})  \\
   &= q^{c_\ell-2} (R_{\ell-1}S_{\ell-2}-R_{\ell-2} S_{\ell-1} ) \\
   &= q^{c_\ell-2} q^{c_1+\cdots +c_{\ell-1}-\ell+1}.
\end{align*} 

In  case~\hyperlink{CaseB}{(B)}, we have\footnote{Recall that we take $\q{0} =0$ and $\q{-1} =-q^{-1} \q{1}$.}:
\begin{align*}
   \left( \begin{matrix} S^\prime & \ast \\ -R^\prime & \ast \end{matrix} \right)
   &= \left( \begin{matrix} S_\ell & S_{\ell-1} \\ -R_\ell & -R_{\ell-1} \end{matrix}\right)
      \left( \begin{matrix} \q{2} & 1 \\ -q & 0\end{matrix}\right)^{m-1} \\ 
   &= \left( \begin{matrix} S_\ell & S_{\ell-1} \\ -R_\ell & -R_{\ell-1} \end{matrix}\right)
      \left( \begin{matrix} \q{m} & \q{m-1} \\ -q\q{m-1} & -q\q{m-2}\end{matrix}\right) \\
   &= \left( \begin{matrix} \q{m} S_\ell -q\q{m-1} S_{\ell-1} & \ast \\
     -(\q{m} R_\ell -q\q{m-1} R_{\ell-1} & \ast \end{matrix} \right)
\end{align*}
and
\begin{align*}
   \left( \begin{matrix} S^{\prime\prime} & \ast \\ -R^{\prime\prime} & \ast \end{matrix} \right)
   &= \left(\begin{matrix} S_\ell & S_{\ell-1} \\ -R_\ell & -R_{\ell-1} \end{matrix}\right) 
    \left(\begin{matrix} \q{c_\ell} & 1 \\ -q^{c_\ell-1} & 0 \end{matrix}\right)^{-1}
    \left(\begin{matrix} \q{c_\ell-1} & 1 \\-q^{c_\ell-2} & 0 \end{matrix}\right) \\ 
   &= \left(\begin{matrix} S_\ell & S_{\ell-1} \\ -R_\ell & -R_{\ell-1} \end{matrix}\right)
    \left(\begin{matrix} q^{-1} & 0 \\ -q^{-1} & 1 \end{matrix}\right)\\ 
   &= \left(\begin{matrix} q^{-1} S_\ell -q^{-1} S_{\ell-1} & \ast \\
      -(q^{-1} R_\ell -q^{-1} R_{\ell-1}) & \ast \end{matrix}\right),
\end{align*}
which in turn leads to\footnote{Note here that we do \textbf{not} simplify the $q^{-1}$ factor in
$R^{\prime\prime}/S^{\prime\prime}$.}
\begin{equation*}
   \frac{R^\prime}{S^\prime}  
   = \frac{\q{m} R_\ell -q\q{m-1} R_{\ell-1}}{\q{m} S_\ell -q\q{m-1} S_{\ell-1}}
   \quad \text{and} \quad 
   \frac{R^{\prime\prime}}{S^{\prime\prime}} 
   = \frac{q^{-1} R_\ell - q^{-1} R_{\ell-1}}{q^{-1} S_\ell - q^{-1} S_{\ell-1}},
\end{equation*}
and so
\begin{align*}
   R^{\prime\prime} S^\prime -R^\prime S^{\prime\prime} 
   &=
   (q^{-1}R_\ell-q^{-1}R_{\ell-1})(\q{m} S_\ell -q\q{m-1} S_{\ell-1}) \\ 
   & \qquad -(\q{m} R_\ell -q\q{m-1} R_{\ell-1})(q^{-1}S_\ell -q^{-1}S_{\ell-1}) \\ 
   &= (q^{-1} \q{m}-\q{m-1})(R_\ell S_{\ell-1}-R_{\ell-1} S_\ell)\\
   &= q^{-1}  q^{c_1+\cdots+c_\ell -\ell}.
\end{align*}

In  case~\hyperlink{CaseC}{(C)}, we have:
\begin{align*}
   \left(\begin{matrix} S^\prime & \ast \\ -R^\prime & \ast \end{matrix}\right) 
   &=\left(\begin{matrix} S_\ell & S_{\ell-1} \\ -R_\ell & -R_{\ell-1} \end{matrix}\right) 
    \left(\begin{matrix} \q{c_\ell} & 1 \\ -q^{c_\ell-1} & 0 \end{matrix}\right)^{-1}
    \left(\begin{matrix} \q{c_\ell+1} & 1 \\-q^{c_\ell} & 0 \end{matrix}\right)
    \left(\begin{matrix} \q{2} & 1 \\ -q & 0\end{matrix}\right)^m \\
    &= \left(\begin{matrix} S_\ell & S_{\ell-1} \\ -R_{\ell} & -R_{\ell-1} \end{matrix}\right) 
    \left(\begin{matrix} q & 0 \\ 1 & 1 \end{matrix}\right)
    \left(\begin{matrix} \q{m+1} & \q{m} \\ -q\q{m} & -q\q{m-1} \end{matrix}\right) \\
    &= \left(\begin{matrix} q\q{m+1} S_\ell +S_{\ell-1} & q\q{m} S_\ell+S_{\ell-1} \\
    -(q\q{m+1} R_\ell+R_{\ell-1}) & -(q\q{m} R_\ell +R_{\ell-1})\end{matrix}\right) \\
\shortintertext{and}
   \left(\begin{matrix} S^{\prime\prime} & S_\ell \\ -R^{\prime\prime} & -R_\ell 
     \end{matrix}\right) 
   &= \left(\begin{matrix} S_\ell & S_{\ell-1} \\ -R_\ell & -R_{\ell-1} \end{matrix}\right)
     \left(\begin{matrix} \q{m+2} & 1 \\ -q^{m+1} & 0 \end{matrix}\right),
\end{align*}
which lead in turn to
\begin{equation*}
   \frac{R^\prime}{S^\prime}
   = \frac{q\q{m+1} R_\ell+R_{\ell-1}}{q\q{m+1} S_\ell+S_{\ell-1}}
    \quad \text{and}\quad
   \frac{R^{\prime\prime}}{S^{\prime\prime}}
   = \frac{\q{m+2} R_\ell-q^{m+1} R_{\ell-1}}{\q{m+2} S_\ell-q^{m+1} S_{\ell-1}}.
\end{equation*}

Finally, we infer
\begin{align*}
   R^{\prime\prime}S^\prime-R^\prime S^{\prime\prime} 
   &=
   (\q{m+2} R_\ell- q^{m+1} R_{\ell-1})(q \q{m+1} S_\ell + S_{\ell-1}) \\ & \qquad
   - (\q{m+2} S_\ell-q^{m+1} S_{\ell-1})(q\q{m+1} R_\ell + R_{\ell-1})  \\
   &= (q^{m+2} \q{m+1} +\q{m+2})(R_\ell S_{\ell-1} -R_{\ell-1}S_\ell) \\
   &= q^{c_1+\cdots +c_\ell-\ell} \q{2m+3}.
\end{align*}
These conclude the proof of Theorem~\ref{Theorem1}.
\end{proof}

\begin{definition}\label{Def10}
If $Q\ge 1$,
   for every $f\in \Sigma_Q^*\setminus \{1\}$, we define
\begin{equation*}
   \ov_{Q}(\q{f}) :=R^{\prime\prime} S^\prime -R^\prime S^{\prime\prime},
\end{equation*}
with $R^\prime,R^{\prime\prime}, S^\prime,S^{\prime\prime}$
as in Theorem~\ref{Theorem1},
where for $f=[[2_Q]]$ we take $f^{\prime\prime}=1/1$ 
\mbox{and~$\q{1/1}=1/1$}.
For $f=1$, we set $\ov_Q(\q{1}):=\q{2Q+2}$.
\end{definition}

\begin{corollary}\label{CorollaryValenceExpression}
   Let $f < f^{\prime\prime}$ 
be consecutive elements in $\Sigma_Q$.
Suppose $f \in \Sigma_Q^{(n)}$ is given by \mbox{$f=[[c_1,\dots,c_\ell,2_m]]$},
with $0\le m\le Q-2$ and $c_\ell\ge 3.$
Then
\begin{equation*}
   \ov_Q (\q{f})= q^{Q-1-m}\q{1} \quad \text{and}\quad
   \ov_Q (\q{f^{\prime\prime}})=q^{Q-1-m} \q{2m+3}.
\end{equation*}
\end{corollary}

\begin{examples*}
(\textit{i}) When $f=[[2_{Q}]] \in 
\Sigma_Q^{(n)}$, we have $f^\prime=[[2_{Q-1}]]$, $f^{\prime\prime}=1/1$;
therefore,
\begin{align*}
   \ov_Q(\q{f})=\ov_Q(\q{Q/(Q+1)})=\q{1}.   
\end{align*}
\vspace*{1mm}

(\textit{ii}) When $f=1/1\in\Sigma_Q$, we have 
$f^\prime=[[2_Q]]$, 
$\q{f^\prime}=(\q{Q+1}-1)/\q{Q+1}$,
and since $f^{\prime\prime}=1+1/(Q+1)$, it follows that
$\q{f^{\prime\prime}} = \q{Q+2}/\q{Q+1}$, and thus
\begin{equation*}
   \ov_Q(\q{1/1}) = \q{Q+1} \big(\q{Q+2}-\q{Q+1}+1\big)
   = (1+q^{Q+1}) \q{Q+1} =\q{2Q+2}.
\end{equation*}
\vspace*{1mm}

(\textit{iii}) $1/2=[[2]] <4/7=[[2,4]] <3/5=[[2,3]]$. We are in  case~\hyperlink{CaseA}{(A)} with
\begin{gather*}
   \oq{\sdfrac{1}{2}} 
    = \sdfrac{R^\prime}{S^\prime} =\frac{q}{1+q},\ \ 
      \oq{\sdfrac{4}{7}} 
   =\sdfrac{R}{S} 
   = \frac{q+q^2+q^3+q^4}{1+2q+2q^2+q^3+q^4},\ \
   \oq{\sdfrac{3}{5}} 
    = \sdfrac{R^{\prime\prime}}{S^{\prime\prime}}=\frac{q+q^2+q^3}{1+2q+q^2+q^3},\\    
\shortintertext{therefore}
   \qquad
    R^{\prime\prime} S^\prime -R^\prime S^{\prime\prime} 
   = q^{2+3-2} \q{1} = q^3 \q{1}.
\end{gather*}

\vspace*{1mm}

(\textit{iv}) $2/5=[[3,2]] < 3/7=[[3,2,2]] < 1/2=[[2]]$.
We are in  case~\hyperlink{CaseB}{(B)} with $m=2$ and
\begin{gather*}
   \oq{\frac{2}{5}} =\frac{q^2+q^3}{1+q+2q^2+q^3},\quad 
    \oq{\frac{3}{7}} 
    = \frac{q^2+q^3+q^4}{1+q+2q^2+2q^3+q^4}, \quad
    \oq{\frac{1}{2}} =\frac{q}{1+q}, \\
\shortintertext{which imply}
    R^{\prime\prime} S^\prime -R^\prime S^{\prime\prime}
    = q^{3-1-1} \q{1} = q\q{1}.
\end{gather*}
\vspace*{1mm}

(\textit{v}) $5/8=[[2,3,2]] < 2/3=[[2,2]] < 5/7 =[[2,2,3]]$. 
We are in  case~\hyperlink{CaseC}{(C)} with $m=1$ and
\begin{gather*}
   \oq{\frac{5}{8}} 
    =\frac{R^\prime}{S^\prime} =\frac{q+q^2+2q^3+q^4}{1+2q+2q^2+2q^3+q^4} ,\quad
    \oq{\frac{2}{3}} =\frac{R}{S} =\frac{q+q^2}{1+q+q^2},\\
   \oq{\frac{5}{7}} 
    =
    \frac{R^{\prime\prime}}{S^{\prime\prime}}=\frac{q+2q^2+q^3+q^4}{1+2q+2q^2+q^3+q^4},\\
\shortintertext{thus}
    R^{\prime\prime} S^\prime -R^\prime S^{\prime\prime}= q^{2+2-2} \q{3+2} =q^2 \q{5}.
\end{gather*}
\vspace*{1mm}

(\textit{vi}) $3/7=[[3,2,2]] < 1/2=[[2]] < 4/7 = [[2,4]]$.
We are in  case~\hyperlink{CaseC}{(C)} with $m=2$ and
\begin{gather*}
   \oq{\frac{3}{7}} 
    =\frac{R^\prime}{S^\prime} =\frac{q^2+q^3+q^4}{1+q+2q^2+2q^3+q^4} ,\quad
    \oq{\frac{1}{2}} =\frac{R}{S} =\frac{q}{1+q},\\
    \oq{\frac{4}{7}} 
     =
    \frac{R^{\prime\prime}}{S^{\prime\prime}}=\frac{q+q^2+q^3+q^4}{1+2q+2q^2+q^3+q^4},\\
\shortintertext{therefore}
    R^{\prime\prime} S^\prime -R^\prime S^{\prime\prime}= q^{2-1} \q{3+4} =q \q{7}.
\end{gather*}
\end{examples*}

\begin{remark}\label{Remark_Denominators}
Let us note that, using Theorem~\ref{Theorem1}, 
we can again obtain the interlinks~\eqref{equation_Successor} 
between consecutive elements of $\Sigma_Q$. 

Indeed, in case~\hyperlink{CaseA}{(A)}, we have: 
$s^\prime=s_{\ell-1}$, 
$s=s_\ell$, and
$s^{\prime\prime}=s_\ell-s_{\ell-1}$.
Therefore
\begin{align*}
   \lfloor s^\prime/s\rfloor = \lfloor s_{\ell-1}/s_\ell\rfloor=0\ \
\text{ and } \ \
   s^{\prime\prime} + s^\prime = s.   
\end{align*}

In  case~\hyperlink{CaseB}{(B)}, we have:
\begin{align*}
   s^{\prime\prime}=s_\ell-s_{\ell-1} < s^\prime =ms_\ell -(m-1)s_{\ell-1} <
s=(m+1)s_\ell -ms_{\ell-1},     
\end{align*}
and $s^\prime+s^{\prime\prime}=s$.

In  case~\hyperlink{CaseC}{(C)}, we have: $s^\prime =(m+1) s_\ell+s_{\ell-1}$, $s=s_\ell$, and
$s^{\prime\prime}=(m+2)s_\ell- s_{\ell-1}$, 
so that $\lfloor s^\prime/s\rfloor =m+1$.
Applying  Theorem~\ref{Theorem1} with $q=1$, we infer
\begin{align*}
   s^\prime+s^{\prime\prime}=(2m+3)s =(1+2\lfloor s^\prime/s\rfloor)s 
\end{align*}
\end{remark}

The following identities follow from the definition of $\Delta_{q;\cdot,\cdot}$.
The explicit relations \mbox{between~$R,S$} and their neighbors, in each case, are recorded
in Remark~\ref{Remark_DeterminantCases} below.

\begin{proposition}\label{Proposition_Determinant}
If $f^\prime  < f< f^{\prime\prime}$ are consecutive elements in some set $\Sigma_Q$
and~\mbox{$\q{f^\prime}=R^\prime/S^\prime$,} 
$\q{f}=R/S$, and
$\q{f^{\prime\prime}} = R^{\prime\prime}/S^{\prime\prime}$, 
then
\begin{equation*}
   \begin{cases} (R^{\prime\prime} S^\prime -R^\prime S^{\prime\prime}) S =
    \Delta_{q;f,f^{\prime\prime}} S^\prime 
    +\Delta_{q;f^\prime,f} S^{\prime\prime},\\[6pt]
    (R^{\prime\prime} S^\prime -R^\prime S^{\prime\prime}) R =
    \Delta_{q;f,f^{\prime\prime}} R^\prime 
    +\Delta_{q;f^\prime,f} R^{\prime\prime}.
   \end{cases}
\end{equation*}
\end{proposition}
\begin{proof}
By definition, $\Delta_{q;f,f^{\prime\prime}}
=R^{\prime\prime}S-RS^{\prime\prime}$
and 
$\Delta_{q;f^\prime,f}=RS^\prime-R^\prime S$. Hence   

\begin{align*}
   \Delta_{q;f,f^{\prime\prime}}S^\prime
   +\Delta_{q;f^\prime,f}S^{\prime\prime}
  &= (R^{\prime\prime}S-RS^{\prime\prime})S^\prime
  +(RS^\prime-R^\prime S)S^{\prime\prime}\\
  &= S(R^{\prime\prime}S^\prime-R^\prime S^{\prime\prime}),\\
\shortintertext{and similarly}
  \Delta_{q;f,f^{\prime\prime}}R^\prime
  +\Delta_{q;f^\prime,f}R^{\prime\prime}
  &= (R^{\prime\prime}S-RS^{\prime\prime})R^\prime
  +(RS^\prime-R^\prime S)R^{\prime\prime}\\
  &= R(R^{\prime\prime}S^\prime-R^\prime S^{\prime\prime}).
\end{align*}
\end{proof}

\begin{remark}\label{Remark_DeterminantCases}
Theorem~\ref{Theorem1} and Proposition~\ref{PropositionDeltaq} 
provide the following
explicit relations between $R,S$ and their neighbors.

In  case~\hyperlink{CaseA}{(A)}, we have
$\Delta_{q;f,f^{\prime\prime}} = q^{c_1+\cdots+c_\ell-\ell-1}$
and $\Delta_{q;f^\prime,f}=q^{c_1+\dots+c_\ell -\ell}$,
hence
\begin{equation*}
   S=S^\prime+qS^{\prime\prime} \quad \text{and} \quad R=R^\prime+qR^{\prime\prime}.
\end{equation*}

In case~\hyperlink{CaseB}{(B)}, we have 
$\Delta_{q;f,f^{\prime\prime}} = q^{c_1+\cdots+c_\ell-\ell-1}$
and $\Delta_{q;f^\prime,f}=q^{c_1+\dots+c_\ell-\ell+m}$,
hence
\begin{equation*}
   S=S^\prime+q^{1+m} S^{\prime\prime} \quad \text{and} \quad 
   R=R^\prime+q^{1+m} R^{\prime\prime}.
\end{equation*}

In  case~\hyperlink{CaseC}{(C)}, we have
$\Delta_{q;f,f^{\prime\prime}}  = q^{c_1+\cdots+c_\ell-\ell+1+m}$
and $\Delta_{q;f^\prime,f} =q^{c_1+\dots+c_\ell -\ell}$,
hence
\begin{equation*}
   \q{3+2m} S = q^{1+m} S^\prime +S^{\prime \prime} \quad \text{and}\quad
   \q{3+2m} R = q^{1+m} R^\prime + R^{\prime \prime}.
\end{equation*}

When $f=[[2_Q]]$, we have
\begin{align*}
   & \frac{R}{S}= \frac{R_Q(2_Q)}{S_Q(2_Q)}
    = \frac{q\q{Q}}{\q{Q+1}},\quad \frac{R^\prime}{S^\prime}
    = \frac{R_{Q-1}(2_{Q-1})}{S_{Q-1}(2_{Q-1})}=
      \frac{q\q{Q-1}}{\q{Q}},\quad
     \frac{R^{\prime\prime}}{S^{\prime\prime}}=\frac{1}{1},\\[6pt]
   & \Delta_{q;f,f^{\prime\prime}}  =1,\quad
\Delta_{q;f^\prime,f} = q^Q,\quad
   \text{ and }\quad
   R^{\prime\prime}S^\prime -R^\prime S^{\prime\prime} 
   =\q{Q} -q\q{Q-1} =1,
\end{align*}
hence
\begin{equation*}
   S=S^\prime +q^Q S^{\prime\prime} \quad \text{and}\quad 
   R=R^\prime +q^Q R^{\prime\prime}.
\end{equation*}
\end{remark}

\section{\texorpdfstring{Sum of $q$-indices}{Sum of q-indices}}\label{SectionSumre1}
Next, we provide an explicit formula for the first moment of $\ov_Q$ as a polynomial in $q$.

\begin{theorem}\label{Theoremre1}
The sum of $q$-indices of all elements of 
$\Sigma_Q^*$ is equal to
\begin{equation*}
   \q{T(Q)} := \sum\limits_{f\in\Sigma_Q^*} \ov_Q(\q{f})
   = \q{1} +\q{2Q+2} +\sum\limits_{k=1}^{Q-1} 2^{k-1} q^k
   \left( \q{1} +\q{2(Q-k)+1}\right).
\end{equation*}
\end{theorem}

\begin{proof}
Employing Corollary~\ref{CorollaryValenceExpression}, 
noting that every old fraction
other than $1/1$ is the successor of exactly one 
new $f=[[c_1,\dots,c_\ell,2_m]]$ with $c_\ell\ge3$,
and that
\begin{equation*}
   \mu(K) := \# \big\{ [[c_1,\dots,c_\ell]]: c_1+\cdots +c_\ell-\ell=K,
   c_\ell \ge 3\big\} =2^{K-2},\quad K\ge 2,
\end{equation*}
since $\#\Sigma_K^{(n)}=2^{K-1}$ 
and appending a final digit $2$ is a bijection
from $\Sigma_{K-1}^{(n)}$ onto the words of 
$c$-value $K$ ending in $2$,
we infer
\begin{align*}
   \q{T(Q)} &= \q{1} +\q{2Q+2} 
   + \sum\limits_{m=0}^{Q-2} \left( \q{1} +\q{2m+3}\right)
   q^{Q-1-m}  \mu(Q-m)\\
   & =\q{1} +\q{2Q+2} +
   \sum\limits_{m=0}^{Q-2} 2^{Q-2-m} q^{Q-1-m}
   \left( \q{1}+\q{2m+3} \right).
\end{align*}
The statement then follows by taking $k=Q-1-m$.
\end{proof}

\begin{remark}\label{Remark_moments}
Raising each index to the $r$-th power in 
the proof of Theorem~\ref{Theoremre1} gives, 
\begin{align*}
   \sum\limits_{f\in\Sigma_Q^*}\ov_Q(\q{f})^r
   = \q{T(Q,r)},
\end{align*}
with $\q{T(Q,r)}$ as in~\eqref{equation_mainmoment}.
\end{remark}

\begin{corollary}\label{Corollaryre1}
Let $Q \ge 2$ and
$\displaystyle \q{T(Q)}  = q^{2Q+1} 
+\sum\limits_{n=0}^{2Q} a_n q^n$.
Then
\begin{equation}\label{equationanbis}
   a_n =
   \begin{cases} 
    2, & \text{ if $n=0$;} \\
    3\cdot 2^{n-1}, & \text{ if $1\le n \le Q-1$;} \\
    2^{Q-1}, & \text{ if $n \in \{ Q,Q+1\}$;} \\
    2^{2Q-n}, & \text{ if $Q+2 \le n\le 2Q$.}
   \end{cases}
\end{equation}
\end{corollary}

\begin{proof}
Theorem~\ref{Theoremre1} shows that $\q{T(Q)}$ is a monic polynomial of degree $2Q+1$ with $a_0=2$.
More precisely, we have
   \begin{equation*}
     \q{T(Q)} = 2+q+q^2+\cdots +q^{2Q+1} + \sum\limits_{j=1}^{Q-1} 2^{Q-j-1} q^{Q-j} 
        (2+q+q^2+\cdots +q^{2j}).
    \end{equation*}

Since $1\le j< j+1\le 2j$, we have 
\begin{equation*}
   a_Q = a_{Q+1}=1+\sum\limits_{j=1}^{Q-1} 2^{Q-1-j}
       = 1+ 2^{Q-1} \cdot 2 ( 2^{-1}-2^{-Q}) =2^{Q-1}.
\end{equation*}

When $1\le n\le Q-1$, only those $j$'s with $Q-j\le n$ could
make a non-zero contribution to $a_n$. 
The contribution of $j=Q-n$ to $a_n$ is $2^{Q-1-(Q-n)} \cdot 2=2^n$,
whilst the contribution of $j\in \{ Q-n+1,\dots,Q-1\}$
to $a_n$ is zero if $n=1$, and if $n\ge 2$ is equal to
\begin{equation*}
   \sum\limits_{j=Q-n+1}^{Q-1} 2^{Q-1-j}
    =\sum\limits_{k=0}^{n-2} 2^k =2^{n-1}-1.
\end{equation*}
This leads to
\begin{equation*}
   a_n =1+2^n+2^{n-1}-1 =3\cdot 2^{n-1}\ \ \text{ for all $n\in \{ 1,\dots,Q-1\}$.}
\end{equation*}

The next to highest degree coefficient is $a_{2Q}=1=2^{2Q-2Q}$.
When $Q+2 \le n\le 2Q-1$, only the 
$j$'s with $Q-j+2j = Q+j \ge n$ can make a non-zero contribution to $a_n$.
Since $1\le Q-j\le n-1$ and $n-Q\le Q-1$, we infer
\begin{equation*}
   a_n =1+\sum\limits_{j=n-Q}^{Q-1} 2^{Q-1-j}
   = 1+2^{Q-1}\cdot (2^{Q-n+1}-2^{1-Q})=2^{2Q-n}.
\end{equation*}
\end{proof}

\begin{examples*}

(1) For $Q=3$, the $q$-indices in $\Sigma_3^*$ listed in Table~\ref{TableValences34}
sum to:
%
\begin{align*}
   \q{T(3)} &= \q{8} +\q{5} q +\q{3} 2q^2 +\q{1}(1+q+2q^2)\\
   &= q^7 + q^6 + 2q^5 + 4q^4 + 4q^3 + 6q^2 + 3q + 2.
\end{align*}
\smallskip

(2) For $Q=4$, the $q$-indices 
in $\Sigma_4^*$
given in Table~\ref{TableValences34}
sum to:  
\begin{align*}
   \q{T(4)} &= \q{10} + \q{7} q +\q{5} 2q^2 +\q{3} 4q^3 +\q{1}(1+q+2q^2 +4q^3)\\
   &= q^9 + q^8 + 2q^7 + 4q^6 + 8q^5 + 8q^4 
    + 12q^3 + 6q^2 + 3q + 2.
\end{align*}
\end{examples*}

\begin{table}[tbp]
\centering
\caption{All $q$-indices at levels $3$ and $4$.}
\label{TableValences34}
\setlength{\tabcolsep}{3.7pt}
\renewcommand{\arraystretch}{1.1} 
\begin{tabular}{@{}c*{16}{c}@{}}
\toprule
\text{$f$}
& $\frac{1}{5}$ & $\frac{1}{4}$ & $\frac{2}{7}$ & $\frac{1}{3}$ & $\frac{3}{8}$ & $\frac{2}{5}$
& $\frac{3}{7}$ & $\frac{1}{2}$ & $\frac{4}{7}$ & $\frac{3}{5}$ & $\frac{5}{8}$ & $\frac{2}{3}$
& $\frac{5}{7}$ & $\frac{3}{4}$ & $\frac{4}{5}$ & $\frac{1}{1}$\\
\midrule
$\ovq{3}{f}$
& & $q^2$ & & $q^2\q{3}$ & & $q$
& & $q\q{5}$ & & $q^2$ & & $q^2\q{3}$
& & $1$ & & $\q{8}$\\[4pt]
$\ovq{4}{f}$
& $q^3$ & $q^3\q{3}$ & $q^2$ & $q^2\q{5}$ & $q^3$ & $q^3\q{3}$
& $q$ & $q\q{7}$ & $q^3$ & $q^3\q{3}$ & $q^2$ & $q^2\q{5}$
& $q^3$ & $q^3\q{3}$ & $1$ & $\q{10}$\\
\bottomrule
\end{tabular}
\end{table}

\section{\texorpdfstring{Weighted Stirling expressions for $\q{T(Q,r)}$}{Weighted Stirling expression for T{Q,r}(q)}}\label{Section_Gauss-Stirling}

In this section, if $Q$ and $r$ are fixed, 
to emphasize the fact that $\q{T(Q,r)}$ is a polynomial with the $q$-variable,
we will prefer for it the classical notation 
$T_{Q,r}(q)$, instead.
Also, in this section, we consider the formal 
definition~\eqref{equation_mainmoment} of $T_{Q,r}(q)$
for all $r\ge 0$, as in Remark~\ref{Remark_moments}.

\subsection{\texorpdfstring{$T_{Q,r}(q)$ in terms of Gaussian binomials}
{T{Q,r}(q) with Gaussian binomials}}

Following~\cite{Car1948,Gou1961}, or~\cite{CER2018},
we consider the polynomials
\begin{align*}
 F_0(X)=1\quad \text{ and }\quad F_\ell(X)=\prod_{i=0}^{\ell-1}(X-[i]_q)
 \ \text{ for $\ell\ge1$. }
\end{align*}
In the following lemma, we show that the family $(F_\ell(X))_{\ell\ge 0}$, 
the $q$-analogue of the falling factorial, 
forms a natural monic polynomial basis 
for expressing polynomials in $\ZZ[q][X]$.
Moreover, we describe the expansion coefficients (the second-kind coefficients),
note their nonnegativity, provide the recurrence relation they satisfy, and deduce the corresponding inverse transformation.

\begin{lemma}\label{Lemma_basis}
There are unique coefficients $S_q(r,\ell)\in \ZZ_{\ge 0}[q]$ such that
\begin{align}\label{equation_basis11}
    X^r=\sum_{\ell=0}^r S_q(r,\ell)F_\ell(X)
\end{align}
and the coefficients satisfy the recurrence
\begin{align}\label{equation_RecurrenceS}
 S_q(0,0)=1,\qquad
 S_q(r+1,\ell)=S_q(r,\ell-1)+[\ell]_q S_q(r,\ell)
\end{align}
for $0\le\ell\le r+1$, with indices outside $0\le\ell\le r$ 
taken as zero in row $r$. In particular, $S_q(r,0)=0$ for $r\ge1$.

Furthermore, if we define the coefficients 
$s_q(\ell,j)\in \ZZ[q]$ by the expansion 
\begin{align}\label{equation_Fs}
   F_\ell(X) :=\sum_{j=0}^{\ell}s_q(\ell,j)X^j,   
\end{align}
then $s_q$ and $S_q$ are inverse arrays, in the sense that
\begin{align}\label{equation_inverse}
    \sum_{\ell=j}^r S_q(r,\ell)s_q(\ell,j) = \delta_{j,r},
\end{align}
where $\delta_{j,r}$ is the Kronecker delta. At $q=1$, $F_\ell(X)$ becomes the 
ordinary falling factorial $X^{\underline{\ell}}=X(X-1)\cdots (X-\ell+1)$, with 
$X^{\underline{0}}=1$. 
The specialized coefficients 
$S(r,\ell):=S_q(r,\ell)|_{q=1}$ and $s(\ell,j):=s_q(\ell,j)|_{q=1}$ 
are the classical Stirling numbers of the second and first kind, 
respectively.
\end{lemma}

\begin{proof}
Since each $F_\ell(X)$ is a monic polynomial of degree $\ell$, 
the set $\{F_0(X), F_1(X), \dots, F_r(X)\}$ 
forms a basis for the $\ZZ[q]$-module of polynomials of degree at most $r$. 
Thus, any polynomial $X^r$ can be uniquely expressed as a linear combination 
$\sum_{\ell=0}^r c_\ell F_\ell(X)$
with coefficients~$c_\ell \in \ZZ[q]$. This proves 
the existence and uniqueness of the coefficients $S_q(r,\ell)$.

From the definition of $F_\ell(X)$, we have the relation
\begin{align*}
   F_{\ell+1}(X) = (X - [\ell]_q)F_\ell(X),
\end{align*}
which can be rearranged as
\begin{align*}
   X F_\ell(X) = F_{\ell+1}(X) + [\ell]_q F_\ell(X).
\end{align*}
Multiplying the expansion \eqref{equation_basis11} by $X$ 
and substituting the relation for $X F_\ell(X)$, yields
\begin{align*}
   X^{r+1} &= \sum_{\ell=0}^r S_q(r,\ell) 
   \big( F_{\ell+1}(X) + [\ell]_q F_\ell(X) \big) \\
          &= \sum_{\ell=0}^r S_q(r,\ell) F_{\ell+1}(X) 
          + \sum_{\ell=0}^r [\ell]_q S_q(r,\ell) F_\ell(X).
\end{align*}
Shifting the index in the first sum by setting 
$k = \ell + 1$ (so $\ell = k - 1$), we obtain
\begin{align*}
   X^{r+1} &= \sum_{k=1}^{r+1} S_q(r,k-1) F_k(X) 
     + \sum_{k=0}^r [k]_q S_q(r,k) F_k(X).
\end{align*}
Extending the summation ranges \mbox{to $0 \le \ell \le r+1$}
by renaming the dummy index~$k$ back to~$\ell$ 
with the convention that $S_q(r,\ell) = 0$ for $\ell < 0$ or $\ell > r$, 
we can combine the sums:
\begin{align*}
   X^{r+1} &= \sum_{\ell=0}^{r+1} 
   \big( S_q(r,\ell-1) + [\ell]_q S_q(r,\ell) \big) F_\ell(X).
\end{align*}
By the uniqueness of the expansion for $X^{r+1}$, 
we can identify the coefficients of $F_\ell(X)$ 
to obtain the recurrence relation~\eqref{equation_RecurrenceS}. 

Since the right-hand side of \eqref{equation_RecurrenceS} 
involves only addition and multiplication of polynomials 
with nonnegative coefficients, and $S_q(0,0) = 1 \ge 0$, 
it follows by induction on $r$ that all $S_q(r,\ell)$ 
have nonnegative coefficients. Finally, setting $\ell = 0$ 
in the recurrence gives 
$S_q(r+1,0) = S_q(r,-1) + [0]_q S_q(r,0) = 0 + 0 = 0$, 
which implies $S_q(r,0) = 0$ for all $r \ge 1$.

To prove the inverse relation \eqref{equation_inverse}, 
we substitute the expansion~\eqref{equation_Fs} 
into the basis expansion \eqref{equation_basis11}:
\begin{align*}
   X^r &= \sum_{\ell=0}^r S_q(r,\ell) F_\ell(X) 
       = \sum_{\ell=0}^r S_q(r,\ell) 
       \sum_{j=0}^\ell s_q(\ell,j) X^j.
\end{align*}
Interchanging the order of summation, 
the condition $0 \le j \le \ell \le r$ 
becomes $0 \le j \le r$ and $j \le \ell \le r$. Thus,
\begin{align*}
   X^r &= \sum_{j=0}^r \left( \sum_{\ell=j}^r 
   S_q(r,\ell) s_q(\ell,j) \right) X^j.
\end{align*}
Since the monomials $X^0,\ldots,X^r$ are linearly independent, the inner sum is exactly 
the Kronecker delta $\delta_{j,r}$. 
This proves \eqref{equation_inverse}.

Finally, setting $q=1$, the $q$-integer $[i]_q$ 
becomes the ordinary integer $i$. 
The polynomial~$F_\ell(X)$ reduces to 
the ordinary falling factorial 
$X^{\underline{\ell}}$. 
The coefficients $S(r,\ell)$ and $s(\ell,j)$ then satisfy 
the classical defining relations and recurrences for 
the Stirling numbers of the second and first kind, respectively.
\end{proof}

For $m,\ell\ge0$, the \textit{factorial} of a $q$-integer is defined by 
$[m]_q!:=\prod_{a=1}^m[a]_q$.
Then, the \textit{Gaussian binomial coefficient} is given by
\begin{align*}
 \binom{m}{\ell}_q=\frac{[m]_q!}{[\ell]_q![m-\ell]_q!},\ 
      \text{ if $0\le\ell\le m$,\quad and\quad  }
 \binom{m}{\ell}_q=0,\ \text{ if $\ell>m$.}
\end{align*}
Here, the quotient is a rational function in $q$, which in fact is a polynomial.
For a few historical notes, see~\cite{M-GO2021}.

The next lemma relates the Gaussian binomials with 
the values of $F_\ell(\cdot)$ 
at $q$-integers. 

\begin{lemma}\label{Lemma_evaluation}
For all $m, \ell\ge 0$, we have
\begin{align}\label{equation_FlGauss}
 F_\ell([m]_q)=q^{\binom{\ell}{2}}[\ell]_q!\binom{m}{\ell}_q.
\end{align}
\end{lemma}

\begin{proof}
First, we show that the Gaussian binomial coefficient 
$\binom{m}{\ell}_q$ is a polynomial in $q$ 
with nonnegative coefficients.
For $1 \le \ell \le m-1$, we use the identity 
$[m]_q = [\ell]_q + q^\ell [m-\ell]_q$ to deduce the $q$-Pascal recurrence:
\begin{align*}
   \binom{m-1}{\ell-1}_q + q^\ell \binom{m-1}{\ell}_q
   &= \frac{[m-1]_q!}{[\ell-1]_q![m-\ell]_q!} 
   + q^\ell \frac{[m-1]_q!}{[\ell]_q![m-1-\ell]_q!} \\
   &= \frac{[m-1]_q! [\ell]_q}{[\ell]_q![m-\ell]_q!} 
   + \frac{q^\ell [m-1]_q! [m-\ell]_q}{[\ell]_q![m-\ell]_q!} \\
   &= \frac{[m-1]_q! \big( [\ell]_q 
   + q^\ell [m-\ell]_q \big)}{[\ell]_q![m-\ell]_q!} \\
   &= \frac{[m-1]_q! [m]_q}{[\ell]_q![m-\ell]_q!} 
   = \frac{[m]_q!}{[\ell]_q![m-\ell]_q!} = \binom{m}{\ell}_q.
\end{align*}

Since the boundary values are $\binom{m}{0}_q = \binom{m}{m}_q = 1$, 
this recurrence, together with induction on $m$, 
proves that $\binom{m}{\ell}_q$ is indeed 
a polynomial in $q$ with nonnegative integer coefficients.

Next, we evaluate $F_\ell([m]_q)$ for $0 \le \ell \le m$. 
Using the definition of the $q$-integer, 
we can factor each term in the product:
\begin{align*}
   [m]_q - [i]_q = \frac{q^m - 1}{q - 1} - \frac{q^i - 1}{q - 1} 
   = \frac{q^m - q^i}{q - 1} 
   = q^i \frac{q^{m-i} - 1}{q - 1} 
   = q^i [m-i]_q.
\end{align*}
Substituting this into the definition of $F_\ell(X)$, gives
\begin{align*}
   F_\ell([m]_q) 
   &= \prod_{i=0}^{\ell-1} \big( [m]_q - [i]_q \big) 
   = \prod_{i=0}^{\ell-1} q^i [m-i]_q 
   = q^{\sum_{i=0}^{\ell-1} i} \prod_{i=0}^{\ell-1} [m-i]_q 
   = q^{\binom{\ell}{2}} \prod_{k=m-\ell+1}^{m} [k]_q.
\end{align*}
The remaining product can be expressed in terms of $q$-factorials:
\begin{align*}
   \prod_{k=m-\ell+1}^{m} [k]_q 
   = \frac{[m]_q!}{[m-\ell]_q!} 
   = \frac{[m]_q!}{[\ell]_q! [m-\ell]_q!} [\ell]_q! 
   = \binom{m}{\ell}_q [\ell]_q!.
\end{align*}
Combining these results yields~\eqref{equation_FlGauss}.
If $\ell > m$, the product defining $F_\ell([m]_q)$ 
includes the factor $[m]_q - [m]_q = 0$, so $F_\ell([m]_q) = 0$. 
This matches the definition $\binom{m}{\ell}_q = 0$ for $\ell > m$, 
so the formula holds for all $\ell \ge 0$.
\end{proof}

Now, we can deduce an expression of $T_{Q,r}(q)$ in terms of the
Gaussian binomials.

\begin{theorem}\label{Theorem_Gauss}
For $Q\ge2$ and $r\ge1$, we have
\begin{align*}
 T_{Q,r}(q)
 &=1+q^r\sum_{j=0}^{Q-2}(2q^r)^j
 \\&\quad
    +\sum_{\ell=1}^{r} S_q(r,\ell)q^{\binom{\ell}{2}}[\ell]_q!
 \left(\binom{2Q+2}{\ell}_q
       +q^r\sum_{j=1}^{Q-1}(2q^r)^{Q-1-j}\binom{2j+1}{\ell}_q\right).
\end{align*}
\end{theorem}

\begin{proof}
First, we expand the sum in \eqref{equation_mainmoment} 
by distributing the terms inside the parentheses:
\begin{align}\label{equation_TQrq}
   T_{Q,r}(q) = 1 + [2Q+2]_q^r 
   + \sum_{k=1}^{Q-1} 2^{k-1} q^{kr} 
   + \sum_{k=1}^{Q-1} 2^{k-1} q^{kr} [2(Q-k)+1]_q^r.
\end{align}

The third term is
\begin{align}\label{equation_3rdterm}
   \sum_{k=1}^{Q-1} 2^{k-1} q^{kr} 
      = q^r \sum_{k=1}^{Q-1} (2q^r)^{k-1} 
      = q^r \sum_{j=0}^{Q-2} (2q^r)^j.
\end{align}

For the fourth term, we substitute $j = Q - k$. 
As $k$ runs from $1$ to $Q-1$, $j$ runs \mbox{from $Q-1$} down to $1$. 
Since $k = Q - j$, we have $2(Q-k)+1 = 2j+1$, 
and the weight becomes:
\begin{align*}
   2^{k-1} q^{kr} = 2^{Q-j-1} q^{(Q-j)r} 
      = 2^{Q-1-j} (q^r)^{Q-1-j} \cdot q^r 
      = q^r (2q^r)^{Q-1-j}.
\end{align*}
Thus, the fourth term is
\begin{align}\label{equation_4thterm}
   \sum_{k=1}^{Q-1} 2^{k-1} q^{kr} [2(Q-k)+1]_q^r 
   = \sum_{j=1}^{Q-1} q^r (2q^r)^{Q-1-j} [2j+1]_q^r.
\end{align}

Now, we apply the expansion from Lemma~\ref{Lemma_basis} 
evaluated at $X = [m]_q$, combined with Lemma~\ref{Lemma_evaluation}. 
Since $S_q(r,0) = 0$ for $r \ge 1$, the $\ell=0$ term vanishes, 
and we obtain:
\begin{align}\label{equation_mqGb}
   [m]_q^r = \sum_{\ell=1}^r S_q(r,\ell) F_\ell([m]_q) 
          = \sum_{\ell=1}^r 
           S_q(r,\ell) q^{\binom{\ell}{2}} [\ell]_q! \binom{m}{\ell}_q.
\end{align}
For convenience, 
let $A_{r,\ell} := S_q(r,\ell) q^{\binom{\ell}{2}} [\ell]_q!$. 
Then formula~\eqref{equation_mqGb} gives:
\begin{align}\label{equation_AB}
    [2Q+2]_q^r &= \sum_{\ell=1}^r A_{r,\ell} \binom{2Q+2}{\ell}_q
      \text{\qquad and\qquad  }
   [2j+1]_q^r = \sum_{\ell=1}^r A_{r,\ell} \binom{2j+1}{\ell}_q.
\end{align}

Substituting~\eqref{equation_3rdterm} and~\eqref{equation_4thterm}
into~\eqref{equation_TQrq} and then employing~\eqref{equation_AB}, we conclude:
\begin{align*}
   T_{Q,r}(q) &= 
   1 + q^r \sum_{j=0}^{Q-2} (2q^r)^j 
   + \sum_{\ell=1}^r A_{r,\ell} \binom{2Q+2}{\ell}_q 
   + \sum_{j=1}^{Q-1} q^r (2q^r)^{Q-1-j} 
   \sum_{\ell=1}^r A_{r,\ell} \binom{2j+1}{\ell}_q\\
   &= 1 + q^r \sum_{j=0}^{Q-2} (2q^r)^j 
         + \sum_{\ell=1}^r A_{r,\ell} \left( \binom{2Q+2}{\ell}_q 
         + q^r \sum_{j=1}^{Q-1} (2q^r)^{Q-1-j} \binom{2j+1}{\ell}_q \right).
\end{align*}
\end{proof}

\subsection{Limiting Moments and Weighted Stirling Numbers}

For a real parameter $u$, we define the weighted Stirling numbers 
of the second kind,~$S(r,\ell;u)$, by the exponential generating function
\begin{equation}\label{equation_weighted}
 \sum_{r\ge0}S(r,\ell;u)\frac{z^r}{r!}
    = e^{uz}\frac{(e^z-1)^\ell}{\ell!}.
\end{equation}
This defines Carlitz's array $R(r,\ell,u)$ \cite[(3.1)--(3.5), (3.9)]{Car1980}.
Because the right side starts at degree $\ell$, 
since $(e^z-1)^\ell = z^\ell + \cO (z^{\ell+1})$, 
we have $S(r,\ell;u)=0$ for $\ell>r$.

\begin{lemma}\label{Lemma_weighted}
For all integers $m\ge 0$ and $r\ge 0$, we have:
\begin{align}
 (m+u)^r &= \sum_{\ell=0}^r \ell!\binom{m}{\ell} S(r,\ell;u) \label{equation_powersA} \\
 \shortintertext{and}
 S(r,\ell;u) &= \sum_{k=0}^r \binom{r}{k} u^{r-k} S(k,\ell). \label{equation_powersB}
\end{align}
\end{lemma}

\begin{proof}
We start with the binomial theorem and expand the series using the expansion~\eqref{equation_weighted}:
\begin{align*}
 \sum_{r\ge0}(m+u)^r\frac{z^r}{r!}
 &= e^{(m+u)z} = e^{uz} \bigl(1 + (e^z-1)\bigr)^m \\
 &= \sum_{\ell=0}^m \binom{m}{\ell} e^{uz}(e^z-1)^\ell \\
 &= \sum_{\ell=0}^m \binom{m}{\ell} \ell! \sum_{r\ge0} S(r,\ell;u)\frac{z^r}{r!}.
\end{align*}
Identifying the coefficients from both sides yields formula~\eqref{equation_powersA}. 

At $u=0$, this identity reduces to the standard expansion of $m^r$ 
in terms of the falling factorial $m^{\underline{\ell}} = \ell!\binom{m}{\ell}$. 
Since both sides of \eqref{equation_powersA} are polynomials in $m$, 
and they agree at all nonnegative integers $m$, 
they must be identically equal as polynomials. 
The uniqueness of the falling factorial expansion implies that 
$S(r,\ell;0) = S(r,\ell)$, the classical Stirling numbers of the second kind.

To prove the second identity \eqref{equation_powersB}, we observe 
that the generating function in \eqref{equation_weighted} can be 
also written as the product of the generating functions for $u^j$ and $S(k,\ell)$:
\begin{align*}
 e^{uz}\frac{(e^z-1)^\ell}{\ell!}
 &= \left(\sum_{j\ge0} u^j \frac{z^j}{j!}\right)
    \left(\sum_{k\ge0} S(k,\ell) \frac{z^k}{k!}\right).
\end{align*}
Multiplying the series, we see that the coefficient of $z^r/r!$, obtained 
by summing over \mbox{all~$k, j \ge 0$} such that $k+j=r$, that is, $j=r-k$, 
is given by
\begin{align*}
 \sum_{k=0}^r \frac{r!}{k!(r-k)!} u^{r-k} S(k,\ell) 
 &= \sum_{k=0}^r \binom{r}{k} u^{r-k} S(k,\ell),
\end{align*}
so that, the identity~\eqref{equation_powersB} follows.
\end{proof}

The next result gives the particular value $T_{Q,r}(1)$ in terms of the 
\mbox{weighted Stirling numbers.}
\begin{proposition}\label{Proposition_weighted}
For $Q\ge2$ and $r\ge0$, we have
\begin{align*}
 T_{Q,r}(1) = 2^{Q-1} + (2Q+2)^r
 + 2^{r+Q-2} \sum_{\ell=0}^r \ell! S(r,\ell;3/2)
                     \sum_{m=0}^{Q-2} 2^{-m} \binom{m}{\ell}.
\end{align*}
\end{proposition}

\begin{proof}
At $q=1$, the expression~\eqref{equation_TQrq} reduces to
\begin{align}\label{equation_TQrqe1}
   T_{Q,r}(1) 
   &= 1 + (2Q+2)^r + (2^{Q-1}-1)
   + \sum_{k=1}^{Q-1} 2^{k-1} (2(Q-k)+1)^r .
\end{align}
The sum on the right-side can be rewritten as 
\begin{align*}
  \sum_{k=1}^{Q-1} 2^{k-1} (2(Q-k)+1)^r
 &= \sum_{m=0}^{Q-2} 2^{Q-m-2} \bigl(2(m+3/2)\bigr)^r
 = 2^{r+Q-2} \sum_{m=0}^{Q-2} 2^{-m} (m+3/2)^r.
\end{align*}
Now, we apply~\eqref{equation_powersA} 
with $u=3/2$ to expand $(m+3/2)^r$, and then change the order of summation:
\begin{align*}
 2^{r+Q-2} \sum_{m=0}^{Q-2} 2^{-m} (m+3/2)^r
 &= 2^{r+Q-2} \sum_{m=0}^{Q-2} 2^{-m} 
 \sum_{\ell=0}^r \ell! \binom{m}{\ell} S(r,\ell;3/2)\\
 &= 2^{r+Q-2} \sum_{\ell=0}^r \ell! S(r,\ell;3/2) \sum_{m=0}^{Q-2} 2^{-m} \binom{m}{\ell}.
\end{align*}
Inserting this into~\eqref{equation_TQrqe1}, gives the stated formula.
\end{proof}

Now, letting $Q$ tend to infinity,
we can apply the formula obtained in Proposition~\ref{Proposition_weighted}
to deduce an expression for the limit moment 
\begin{align*}
   M_r=\lim_{Q\to\infty}2^{-Q}T_{Q,r}(1)
\end{align*}
in terms the Stirling numbers.
Moreover, we observe that $M_r /r!$ are the coefficients of 
the Taylor expansion of a simple rational-exponential expression.
\begin{theorem}\label{Theorem_LimitMoment}
For a fixed $r\ge0$, the limit $M_r = \lim_{Q\to\infty} 2^{-Q} T_{Q,r}(1)$ 
exists and satisfies
\begin{align} \label{equation_limit_moment_qe1} 
 M_r &= \frac{1}{2} + \sum_{j=1}^\infty 2^{-j-1} (2j+1)^r
      = \frac{1}{2} + 2^{r-1} \sum_{\ell=0}^r \ell! S(r,\ell;3/2).
\end{align}
The exponential generating function near $z=0$ is given by
\begin{align}\label{equation_limit_egf}
 \sum_{r\ge0} M_r \frac{z^r}{r!}
    = \frac{e^{z}}{2-e^{2z}}.
\end{align}
\end{theorem}

\begin{proof}
Dividing the expression for $T_{Q,r}(1)$ from~\eqref{equation_TQrqe1} by $2^Q$ yields
\begin{align*}
 2^{-Q} T_{Q,r}(1) = \frac{1}{2} + 2^{-Q}(2Q+2)^r + \sum_{j=1}^{Q-1} 2^{-j-1} (2j+1)^r.
\end{align*}
Here, the sequence $(2^{-Q}(2Q+2)^r)_Q$ tends to $0$ as $Q$ tends to infinity.
Completing the sum on the right-side to an infinite absolutely convergent series, 
we see that its tail also converges to zero as $Q\to\infty$.
These prove the first equality in formula~\eqref{equation_limit_moment_qe1}.

To derive the second, we first note the identity 
$\sum_{m=0}^\infty 2^{-m} \binom{m}{\ell} = 2$. 
Then, taking the limit as $Q \to \infty$ in 
Proposition~\ref{Proposition_weighted}, 
the finite sum over $m$ becomes the infinite series, which evaluates to $2$. 
The factor $2^{r+Q-2}$ divided by $2^Q$ becomes $2^{r-2}$. 
Then, multiplying together all the terms proves the second equality 
in~\eqref{equation_limit_moment_qe1}.

To find the exponential generating function \eqref{equation_limit_egf}, 
we choose $|z| < (\log 2)/2$. 
The double sum over $j$ and $r$ is absolutely convergent because:
\begin{align*}
 \sum_{j\ge1} 2^{-j-1} \sum_{r\ge0} \frac{((2j+1)|z|)^r}{r!}
 = \sum_{j\ge1} 2^{-j-1} e^{(2j+1)|z|},
\end{align*}
which is a geometric series with ratio $e^{2|z|}/2 < 1$. 
We can therefore change the order of summation.
Setting $m = j-1$ after summing over $r$, we derive:
\begin{align*}
   \sum_{r\ge0} M_r \frac{z^r}{r!}
    = \frac{1}{2} e^z + \sum_{j=1}^\infty 2^{-j-1} e^{(2j+1)z} 
    = \frac{1}{2} e^z + \frac{e^{3z}}{4} \sum_{m=0}^\infty \left( \frac{e^{2z}}{2} \right)^m 
    = \frac{1}{2} e^z + \frac{e^{3z}}{4} \frac{1}{1 - e^{2z}/2},
\end{align*}
from which~\eqref{equation_limit_egf} follows.
\end{proof}

\begin{remark}
Using the generating function formula~\eqref{equation_limit_egf} with
$G(z) = \frac{e^z}{2-e^{2z}}$, we have the relation 
$(2-e^{2z})G(z) = e^z$. Expanding both sides implies
\begin{align*}
   \left( 2 - \sum_{k=0}^\infty 2^k \frac{z^k}{k!} \right) 
   \left( \sum_{n=0}^\infty M_n \frac{z^n}{n!} \right) 
   = \sum_{r=0}^\infty 1 \cdot \frac{z^r}{r!}.
\end{align*}
Equating the coefficient of $z^r/r!$ on both sides yields 
\begin{align*}
   2M_r - \sum_{k=0}^r \binom{r}{k} 2^k M_{r-k} = 1,
\end{align*}
from which we obtain the recurrence
\begin{align}\label{equation_ReccurenceMr}
   M_r = 1 + \sum_{k=1}^r \binom{r}{k} 2^k M_{r-k}\ \ \text{ for $r\ge 1$}.
\end{align}
\end{remark}
Using recurrence~\eqref{equation_ReccurenceMr}, 
we can compute the first few limiting moments:
$M_0=1$,
$M_1=3$, $M_2=17$, $M_3=147$, \mbox{and $M_4=1697$.}
This is sequence~\cite[{\href{https://oeis.org/A080253}{A080253}}]{OEIS},
which counts the number of elements in the Coxeter complex of type $\mathtt{B_r}$ (or $\mathtt{C_r}$).
In particular,~\eqref{equation_ReccurenceMr} implies that for $r\ge 0$,
$M_r$ is always a positive odd integer.
More generally, for any integer $K\ge 2$,
the recurrence~\eqref{equation_ReccurenceMr} 
and Theorem~\ref{Theorem_LimitMoment}
can be used to show that the sequence $M_r\pmod K$ is eventually periodic.


\subsection*{Acknowledgments}
The authors thank Vi Anh Nguyen for several discussions on the topic of the paper and  Alexander Thomas for useful comments and pointing to \cite{JPT2026}.


\vspace{6mm}

\end{document}